\documentclass[11pt,reqno]{amsart}
\usepackage[T1]{fontenc}
\usepackage{lmodern}
\usepackage[a4paper,margin=26mm]{geometry}
\usepackage{mathtools,amssymb,amsthm,mathrsfs}
\usepackage{enumitem}
\usepackage{microtype}
\usepackage[hidelinks]{hyperref}
\numberwithin{equation}{section}
\newtheorem{theorem}{Theorem}[section]
\newtheorem{proposition}[theorem]{Proposition}
\newtheorem{lemma}[theorem]{Lemma}
\newtheorem{corollary}[theorem]{Corollary}
\theoremstyle{definition}
\newtheorem{definition}[theorem]{Definition}
\newtheorem{remark}[theorem]{Remark}
\newcommand{\kk}{\mathbb Q(q)}
\newcommand{\A}{\mathcal A_0}
\newcommand{\Aint}{\mathscr A}
\newcommand{\R}{\mathscr R}
\newcommand{\U}{U_q^-(\mathfrak g)}
\newcommand{\Ui}{U^-}
\newcommand{\wt}{\operatorname{wt}}
\newcommand{\height}{\operatorname{ht}}
\newcommand{\Ker}{\operatorname{Ker}}
\newcommand{\im}{\operatorname{Im}}
\newcommand{\id}{\operatorname{id}}
\newcommand{\te}{\widetilde e}
\newcommand{\tf}{\widetilde f}
\newcommand{\adE}{\mathsf E}
\newcommand{\adF}{\mathsf F}
\newcommand{\adK}{\mathsf K}
\newcommand{\qbinom}[3]{\begin{bmatrix}#1\\#2\end{bmatrix}_{#3}}
\newcommand{\Li}{L(\infty)}
\newcommand{\Bi}{B(\infty)}
\newcommand{\Ll}{L(\lambda)}
\newcommand{\Bl}{B(\lambda)}
\newcommand{\rank}{\operatorname{rank}}

\DeclareMathOperator{\val}{\nu_q}
\allowdisplaybreaks[2]
\setlist[enumerate]{label=\textup{(\roman*)},leftmargin=2.1em,itemsep=2pt}
\hypersetup{
	pdftitle={A new proof of the existence of crystal bases without the grand-loop argument},
	pdfauthor={}
}
\title[Crystal bases without the grand loop]
{A new proof of the existence of crystal bases without the grand-loop argument}

\author{Shaolong Han}
\address{Department of Mathematics, Shantou University, Shantou 515821, People's Republic of China}
\email{slhan@stu.edu.cn}


\begin{document}
\begin{abstract}
We give an alternative algebraic proof of Kashiwara's crystal basis existence theorem for symmetrizable quantum Kac--Moody algebras of finite rank, both for the negative half and for integrable highest-weight modules. Rank-one double-string decompositions and arithmetic integrality close a height induction within the negative half, establishing its crystal basis, near-orthonormality and invariance under Kashiwara's involution. Right-string truncation then yields the highest-weight crystal bases and the standard projection compatibility. No crystal or canonical basis existence theorem is invoked.
\end{abstract}
\maketitle

\section{Introduction}

Crystal bases describe the negative half of a quantum group and its integrable highest-weight modules at $q=0$.
For symmetrizable Kac--Moody algebras with finitely many simple roots, Kashiwara constructed these bases from successive lowering operators applied to the unit or to a highest-weight
vector \cite{Kashiwara1991,Kashiwara1995}.
The main difficulty is to prove raising stability of the resulting word lattices and linear independence of their distinct nonzero word residues.
Kashiwara's grand-loop argument proves these properties together with tensor-product and highest-weight projection compatibility through a simultaneous induction.

Other constructions provide useful comparisons.
In finite type ADE, Lusztig's PBW and braid-group construction reduces the canonical-basis construction to rank-two calculations; an elementary account is given in \cite{Tingley2016}.
Lusztig's geometric construction of canonical bases uses perverse sheaves; see \cite[Part~II]{Lusztig1993}.
Perfect bases of locally finite modules and biperfect bases of maximal unipotent coordinate rings provide related settings for crystal structures compatible with Chevalley actions
\cite{BerensteinKazhdan2007,BaumannKamnitzerKnutson2021}.
The perfect-basis comparison theorems assume the required linear bases. Our argument establishes the basis properties directly for Kashiwara's lowering-word lattices in the general
symmetrizable setting.

We prove the crystal-basis properties of the negative-half word lattice without using any highest-weight crystal basis.
The proof also gives near-orthonormality and invariance under Kashiwara's involution. Right-string truncation then gives the highest-weight crystal bases and their standard projection properties; see Theorem~\ref{thm:main}.
The essential comparison takes place within the negative half and separates its construction from the passage to highest-weight modules.

At each height, we compare the lattices obtained by one left or right lowering step from lower heights.
An orthogonal double-string decomposition is obtained from a rank-one adjoint action on the kernel of the right $q$-derivation.
For a lower-height word, the inductive near-orthonormality and this orthogonal decomposition make the highest-coefficient norms regular, with nonnegative constant terms summing to one.
Arithmetic integrality makes these constants integers. Thus exactly one double-string position survives modulo $q$.
The local string rule recovers each right generator by a left lowering step, with error in $q$ times the sum of the two lattices. Nakayama's lemma and the involution identify them.
Keeping the errors in this sum allows the crystal-basis properties to be established before near-orthonormality at the current height is available.

For each simple root, right-string truncation identifies an intermediate quotient with the tensor product of the adjoint module and a finite-dimensional rank-one module.
Comparison of the finite and infinite string rules gives lowering compatibility and raising compatibility on crystal elements with nonzero projected residue.
The image lattice equals the highest-weight word lattice, and the surviving negative-half crystal elements map bijectively to its crystal basis.
The local representation-theoretic inputs are proved in the paper, and no crystal or canonical basis existence theorem is used.

The paper is organized as follows.
Section~\ref{sec:setup} fixes the conventions and states the main theorem. Section~\ref{sec:algebra} develops the derivations, string projections, bilinear form and lattice preliminaries.
Section~\ref{sec:rank-one} proves the local
string rules for the infinite and finite rank-one models.
Section~\ref{sec:double} constructs the adjoint module and the orthogonal double-string decomposition.
Section~\ref{sec:induction} completes the height induction in the negative half. Section~\ref{sec:highest} constructs the highest-weight crystal bases and proves the projection statements by right-string truncation.

\section{Setup and main results}\label{sec:setup}

Fix a finite set $I$ and a symmetrizable generalized Cartan matrix $A=(a_{ij})_{i,j\in I}$:
\begin{equation}\label{eq:cartan}
	a_{ii}=2,\qquad a_{ij}\in\mathbb Z_{\leq0}\ (i\ne j),\qquad
	d_i a_{ij}=d_j a_{ji},\qquad d_i\in\mathbb Z_{>0}.
\end{equation}
Fix a realization with weight lattice $P$, linearly independent
simple roots $\alpha_i\in P$, and simple coroots
$h_i\in\operatorname{Hom}_{\mathbb Z}(P,\mathbb Z)$ satisfying
$\langle h_i,\alpha_j\rangle=a_{ij}$. Let $\mathfrak g$ be the associated Kac--Moody algebra. Put $P_+=\{\lambda\in P:\langle h_i,\lambda\rangle\geq0\ (i\in I)\}$. Let $q$ be indeterminate and $\val$ the valuation at $q=0$ on $\kk$, with $\val(q)=1$ and $\val(0)=+\infty$. Put $q_i=q^{d_i}$, $\A=\{a\in\kk:\val(a)\geq0\}$ and $\Aint=\mathbb Z[q,q^{-1}]$.
For $v=q_i$, define $[n]_v$ for $n\in\mathbb Z$ and $[n]_v!$ for $n\geq0$ by
\begin{equation}\label{eq:q-integers}
	[n]_v=\frac{v^n-v^{-n}}{v-v^{-1}},\qquad
	[n]_v!=\prod_{a=1}^n[a]_v,\qquad
	\qbinom{n}{r}{v}=\frac{[n]_v!}{[r]_v![n-r]_v!}
	\quad(0\leq r\leq n).
\end{equation}
For an element or operator $T$ with parameter $v$, set $T^{(r)}=T^r/[r]_v!$ ($r\geq0$) and $T^{(r)}=0$ ($r<0$). Empty products equal $1$.

We use the standard negative-half presentation and the
integrable highest-weight modules recalled in
\cite[Sections~1.1--1.2 and equation~(3.4.1)]{Kashiwara1991}.

The Serre presentation of $\Ui=\U$ is
\begin{equation}\label{eq:serre}
	\Ui=\kk\langle f_i:i\in I\rangle/(S_{ij}:i\ne j),\qquad
	S_{ij}=\sum_{r=0}^{b_{ij}}(-1)^r f_i^{(r)}f_jf_i^{(b_{ij}-r)},
	\quad b_{ij}=1-a_{ij},
\end{equation}
Here $f_i^{(r)}=f_i^r/[r]_{q_i}!$, and $\deg f_i=-\alpha_i$ gives
\begin{equation}\label{eq:grading}
	\Ui=\bigoplus_{\beta\in Q_+}\Ui_{-\beta},\qquad
	Q_+=\sum_{i\in I}\mathbb Z_{\geq0}\alpha_i,\qquad
	\height\!\left(\sum_i n_i\alpha_i\right)=\sum_i n_i.
\end{equation}
For $0\ne x\in\Ui_{-\beta}$, put $\wt x=-\beta$ and $\height x=\height\beta$. Weight-dependent operator formulas extend linearly from nonzero homogeneous vectors.
For $\lambda\in P_+$, fix an integrable type-$1$ highest-weight
$U_q(\mathfrak g)$-module $V(\lambda)=\bigoplus_{\mu\in P}V(\lambda)_\mu$
generated by $0\ne u_\lambda\in V(\lambda)_\lambda$, with conventions
\begin{equation}\label{eq:module-relations}
	K_i|_{V(\lambda)_\mu}=q_i^{\langle h_i,\mu\rangle}\id,
	\qquad [e_i,f_j]=\delta_{ij}\frac{K_i-K_i^{-1}}{q_i-q_i^{-1}}.
\end{equation}
The highest-weight conditions are
\begin{equation}\label{eq:highest-module}
	V(\lambda)=\Ui u_\lambda,\qquad
	e_i u_\lambda=0,\qquad
	K_i u_\lambda=q_i^{\langle h_i,\lambda\rangle}u_\lambda,
	\qquad f_i^{\langle h_i,\lambda\rangle+1}u_\lambda=0.
\end{equation}

Define the left $q$-derivation $\partial_i$ by
\begin{equation}\label{eq:left-derivation}
	\partial_i(f_j)=\delta_{ij},\qquad
	\partial_i(xy)=\partial_i(x)y+
	q_i^{\langle h_i,\wt x\rangle}x\partial_i(y)
	\quad(x,y\text{ homogeneous}).
\end{equation}
Lemmas~\ref{lem:derivations} and~\ref{lem:boson} give the well-defined string shifts
\begin{equation}\label{eq:negative-operators}
	x=\sum_{n\geq0}f_i^{(n)}x_n,\quad \partial_i x_n=0
	\quad\Longrightarrow\quad
	\te_i x=\sum_{n\geq1}f_i^{(n-1)}x_n,\quad
	\tf_i x=\sum_{n\geq0}f_i^{(n+1)}x_n.
\end{equation}
For $x\in V(\lambda)_\mu$, define $\te_i^\lambda,\tf_i^\lambda$
by the shifts~\eqref{eq:negative-operators} on the unique finite expansion
\begin{equation}\label{eq:module-operators}
	\begin{gathered}
		x=\sum_{n\geq0}f_i^{(n)}x_n,\qquad
		x_n\in\Ker e_i\cap V(\lambda)_{\mu+n\alpha_i},\\
		x_n=0\ \text{unless}\
		0\leq n\leq\langle h_i,\mu+n\alpha_i\rangle.
	\end{gathered}
\end{equation}
Corollary~\ref{cor:rank-one-semisimple} and
Proposition~\ref{prop:truncation-module} establish~\eqref{eq:module-operators}.
All string operators send $0$ to $0$.

For $u=1\in\Ui$ or $u=u_\lambda\in V(\lambda)$, use~\eqref{eq:negative-operators}--\eqref{eq:module-operators} to define
\begin{equation}\label{eq:word-lattices}
	\begin{gathered}
		\mathcal W(u)=\{\tf_{i_1}\cdots\tf_{i_r}u:r\geq0,\ i_1,\ldots,i_r\in I\},\qquad
		L(u)=\sum_{w\in\mathcal W(u)}\A w,\\
		B(u)=\{w+qL(u):w\in\mathcal W(u)\}\setminus\{0\}.
	\end{gathered}
\end{equation}
In~\eqref{eq:word-lattices}, write $(\Li,\Bi)$ for $u=1$ and $(\Ll,\Bl)$ for $u=u_\lambda$.

For $\beta\in Q_+$, set
\begin{equation}\label{eq:graded-word-sets}
	L_\beta=\Li\cap\Ui_{-\beta},\qquad
	B_\beta=\Bi\cap(L_\beta/qL_\beta),
\end{equation}
using the graded inclusion $L_\beta/qL_\beta\subseteq\Li/q\Li$.
For $\gamma\notin Q_+$, set $L_\gamma=0$ and $B_\gamma=\varnothing$.
A full graded $\A$-lattice in a weight module $M$ is a direct sum of
finite free lattices $L_\mu\subseteq M_\mu$ with $\kk L_\mu=M_\mu$.
Lattice-preserving operators retain their notation modulo $q$.

For a general integrable type-$1$ weight module $M$,
we use the shifts in~\eqref{eq:negative-operators} on the
decomposition~\eqref{eq:module-operators} with $V(\lambda)$
replaced by $M$.
The underlying rank-one decomposition and the string shifts
are recalled in
\cite[\S2.2, equations~(2.2.1)--(2.2.2)]{Kashiwara1991}.

\begin{definition}\label{def:crystal}
	For an integrable type-$1$ weight $U_q(\mathfrak g)$-module $M$
	with finite-dimensional weight spaces, a crystal basis is a
	pair $(L,B)$ with $L$ a full graded $\A$-lattice,
	$B$ a homogeneous $\mathbb Q$-basis of $L/qL$, and, for every $i\in I$,
	\begin{equation}\label{eq:crystal-axioms}
		\te_iL,\tf_iL\subseteq L,\qquad
		\te_iB,\tf_iB\subseteq B\cup\{0\},\qquad
		\tf_i b=b'\ \Longleftrightarrow\ \te_i b'=b
		\quad(b,b'\in B).
	\end{equation}
	For $\Ui$, use the grading~\eqref{eq:grading} and
	shifts~\eqref{eq:negative-operators}.
\end{definition}

For $\Ui$, \eqref{eq:negative-operators} gives
$\te_i\tf_i=\id$, so \eqref{eq:crystal-axioms} implies $\tf_iB\subseteq B$.

Let $*$ be the $\kk$-linear antiautomorphism of $\Ui$ fixing every $f_i$. For the form in Lemma~\ref{lem:form}, let $(\ ,\ )_0$ denote the constant-term pairing on $L/qL$ when $(L,L)\subseteq\A$.

Define
\begin{equation}\label{eq:projection-map}
	\pi_\lambda:\Ui\longrightarrow V(\lambda),\qquad
	x\longmapsto xu_\lambda.
\end{equation}
If $\pi_\lambda\Li\subseteq\Ll$, let
$\overline\pi_\lambda:\Li/q\Li\to\Ll/q\Ll$ denote the induced map.

\begin{theorem}\label{thm:main}
	For every Cartan datum~\eqref{eq:cartan} and every $\lambda\in P_+$:
	\begin{enumerate}
		\item $(\Li,\Bi)$ is a crystal basis of $\Ui$ in the sense of Definition~\ref{def:crystal}. Every lowering word on $1$ has nonzero residue. For $b,b'\in\Bi$,
		\begin{equation}\label{eq:main-orthonormal}
			(\Li,\Li)\subseteq\A,\qquad
			(b,b')_0=\delta_{bb'},\qquad
			\Li^*=\Li,\qquad\Bi^*=\Bi.
		\end{equation}
		\item $(\Ll,\Bl)$ is a crystal basis of $V(\lambda)$.
		\item The map~\eqref{eq:projection-map} satisfies
		\begin{equation}\label{eq:main-projection}
			\pi_\lambda\Li=\Ll,\qquad
			\{b\in\Bi:\overline\pi_\lambda b\ne0\}
			\xrightarrow[\overline\pi_\lambda]{\sim}\Bl,
		\end{equation}
		\begin{equation}\label{eq:main-operator-projection}
			\tf_i^\lambda\overline\pi_\lambda=\overline\pi_\lambda\tf_i,
			\qquad
			\te_i^\lambda\overline\pi_\lambda b
			=\overline\pi_\lambda\te_i b
			\quad(b\in\Bi,\ \overline\pi_\lambda b\ne0).
		\end{equation}
	\end{enumerate}
\end{theorem}

Theorem~\ref{thm:main} recovers
\cite[Theorems~2, 4 and~5]{Kashiwara1991}
and \cite[Theorem~8.3]{Kashiwara1995}.
The polarization properties in
\cite[Proposition~5.1.2]{Kashiwara1991}
are established in Lemma~\ref{lem:current-orthogonal}
and Corollary~\ref{cor:global-norm}.
Sections~\ref{sec:induction} and~\ref{sec:highest} prove
Theorem~\ref{thm:main} for the negative half and highest-weight
modules, respectively.
The string decomposition and shifts in
\eqref{eq:negative-operators} agree with
\cite[Proposition~3.2.1 and equation~(3.5.1)]{Kashiwara1991}.
The bilinear form of Lemma~\ref{lem:form} has the normalization
of \cite[Proposition~3.4.4]{Kashiwara1991}.

\section{Algebraic preliminaries}\label{sec:algebra}

\subsection{Left and right derivations}
For homogeneous $x$, write $s_i(x)=\langle h_i,\wt x\rangle$. On the free word algebra, let $*$ fix $q,f_i$ and reverse products, and put $D_i=*\partial_i*$. Write $L_f$ and $R_f$ for left and right multiplication by $f$.

\begin{lemma}\label{lem:derivations}
The operators $\partial_i,D_i$ are well defined
on~\eqref{eq:serre}. For $i,j\in I$ and homogeneous $x,y$,
they satisfy
\begin{align}
 D_i(xy)&=q_i^{s_i(y)}D_i(x)y+xD_i(y),\label{eq:right-derivation}\\
 [\partial_i,D_j]&=0,\label{eq:left-right-commute}\\
 [\partial_i,R_{f_j}]&=[D_j,L_{f_i}]=0\ (i\ne j),
 \quad [L_{f_i},R_{f_j}]=0.\label{eq:multiplication-commute}
\end{align}
\end{lemma}
\begin{proof}
On the free word algebra,
\begin{align}
 \partial_i(f_{j_1}\cdots f_{j_N})
 &=\sum_{p:j_p=i}
 q_i^{-\sum_{a<p}a_{ij_a}}
 f_{j_1}\cdots\widehat{f_{j_p}}\cdots f_{j_N},\label{eq:deletion-left}\\
 D_i(f_{j_1}\cdots f_{j_N})
 &=\sum_{p:j_p=i}
 q_i^{-\sum_{a>p}a_{ij_a}}
 f_{j_1}\cdots\widehat{f_{j_p}}\cdots f_{j_N}.\label{eq:deletion-right}
\end{align}
For $b=b_{ij}\geq1$ and $0\leq r<b$, the coefficient of $f_i^{(r)}f_jf_i^{(b-r-1)}$ in $\partial_iS_{ij}$ is
$(-1)^{r+1}q_i^{-r}+(-1)^rq_i^{-r}=0$. Also,
\begin{equation}\label{eq:serre-derivative-other}
 \partial_jS_{ij}
 =f_i^{(b)}\sum_{r=0}^{b}(-1)^rq_i^{r(b-1)}\qbinom{b}{r}{q_i}=0,
 \qquad \partial_kS_{ij}=0\quad(k\notin\{i,j\}).
\end{equation}
For $v=q_i$, the zero in~\eqref{eq:serre-derivative-other} follows from
\begin{equation}\label{eq:quantum-binomial-zero}
 \sum_{r=0}^{b}(-1)^r\qbinom{b}{r}{v}X^r
 =\prod_{a=1}^{b}(1-v^{-b-1+2a}X),\qquad X=v^{b-1}.
\end{equation}
Thus every $\partial_k$ annihilates the Serre generators and
preserves the Serre ideal by~\eqref{eq:left-derivation}.
Since $S_{ij}^*=(-1)^{b_{ij}}S_{ij}$, both $*$ and
$D_k=*\partial_k*$ descend to~\eqref{eq:serre}.

Equations~\eqref{eq:right-derivation} and~\eqref{eq:multiplication-commute} follow from~\eqref{eq:deletion-left}--\eqref{eq:deletion-right}. For~\eqref{eq:left-right-commute}, match each ordered pair of distinct deleted positions in the two compositions. For positions $p$ of color $i$ and $r$ of color $j$, no coefficient changes if $p<r$. If $p>r$, the factors introduced by deleting the other position are $q_i^{a_{ij}}$ and $q_j^{a_{ji}}$, respectively, and are equal by~\eqref{eq:cartan}. This includes $i=j$; a single position cannot be deleted twice.
\end{proof}

\subsection{String projections and a bilinear form}

Each derivative lowers height. Define the locally finite operator
\begin{equation}\label{eq:projector-definition}
 P_i=\sum_{a\geq0}(-1)^aq_i^{-a(a-1)/2}f_i^{(a)}\partial_i^a.
\end{equation}
The corresponding right string shifts are
$\te_i^*=*\te_i*$ and $\tf_i^*=*\tf_i*$, with the left shifts given by~\eqref{eq:negative-operators}.

\begin{lemma}\label{lem:boson}
For each $i$, every $x\in\Ui$ admits a unique finite
decomposition~\eqref{eq:negative-operators}, with components
\begin{equation}\label{eq:projector}
 x_n=q_i^{n(n-1)/2}P_i\partial_i^nx.
\end{equation}
The right decomposition and its coefficients are obtained by applying $*$.
\end{lemma}
\begin{proof}
Fix $i$ and write $v=q_i$, $f=f_i$, $\partial=\partial_i$ and $P=P_i$. The relation
$\partial f=v^{-2}f\partial+1$ gives
\begin{equation}\label{eq:boson-divided}
 \partial f^{(n)}=v^{-2n}f^{(n)}\partial+v^{1-n}f^{(n-1)}\qquad(n\geq0).
\end{equation}
Writing $c_a=(-1)^av^{-a(a-1)/2}$, adjacent terms cancel because
$c_av^{-2a}+c_{a+1}v^{-a}=0$. Using also
$\partial^af=v^{-2a}f\partial^a+v^{1-a}[a]_v\partial^{a-1}$ for $a\geq1$, we obtain
\begin{equation}\label{eq:projector-identities}
 \partial P=Pf=0,\qquad
 \sum_{n\geq0}v^{n(n-1)/2}f^{(n)}P\partial^n=\id.
\end{equation}
For the sum in~\eqref{eq:projector-identities}, the coefficient of $f^{(m)}\partial^m$ is $1$ for $m=0$, and for $m>0$ it is
\[
 (-1)^mv^{-m(m-1)/2}
 \sum_{n=0}^m(-1)^nv^{(m-1)n}\qbinom{m}{n}{v}=0
\]
by~\eqref{eq:quantum-binomial-zero}. Equation~\eqref{eq:projector-identities} gives existence. Since $P$ is the identity on $\Ker\partial$ and kills $f\Ui$, applying $P\partial^n$ to a string expansion gives
$P\partial^n\sum_m f^{(m)}x_m=v^{-n(n-1)/2}x_n$.
This proves uniqueness and~\eqref{eq:projector}. Applying $*$ gives the right decomposition.
\end{proof}

Lemma~\ref{lem:boson} and~\eqref{eq:negative-operators} give
\begin{equation}\label{eq:string-identities}
 \te_i\tf_i=\id,\qquad
 P_i=\id-\tf_i\te_i,\qquad
 \im\tf_i=f_i\Ui,
\end{equation}
and their right-hand counterparts. For $i\ne j$, Lemma~\ref{lem:derivations} makes each operator in $\{L_{f_i},\partial_i\}$ commute with each operator in $\{R_{f_j},D_j\}$. Equations~\eqref{eq:negative-operators} and~\eqref{eq:projector}
express the string shifts as locally finite sums of products
of these operators, so
\begin{equation}\label{eq:kashiwara-commute}
 [\te_i,\tf_j^*]=[\tf_i,\tf_j^*]=0\qquad(i\ne j).
\end{equation}

For $i\in I$ and $n\geq0$, put
$\gamma_{i,n}=\prod_{a=1}^n\frac{1-q_i^2}{1-q_i^{2a}}\in1+q\A$.

Set $(\alpha_i,\alpha_j)_{\rm rt}=d_i a_{ij}$. Let $S_N$ be the symmetric group on $N$ letters. On free words of equal length $N\geq0$, define
\begin{equation}\label{eq:word-pairing}
 (f_{i_1}\cdots f_{i_N},f_{j_1}\cdots f_{j_N})
 =\sum_{\substack{\sigma\in S_N\\ i_a=j_{\sigma(a)}\ (1\leq a\leq N)}}
 q^{-\sum_{a<b,\,\sigma(a)>\sigma(b)}(\alpha_{i_a},\alpha_{i_b})_{\rm rt}}.
\end{equation}
Extend this pairing bilinearly; different degrees pair to zero.

\begin{lemma}\label{lem:form}
The word pairing descends to a homogeneous symmetric bilinear form on $\Ui$ such that
\begin{equation}\label{eq:bilinear-form}
 (1,1)=1,\qquad(f_ix,y)=(x,\partial_i y).
\end{equation}
It satisfies
\begin{equation}\label{eq:form-right-star}
 (xf_i,y)=(x,D_i y),\qquad (x^*,y^*)=(x,y).
\end{equation}
\end{lemma}
\begin{proof}
Inverting $\sigma$ proves symmetry. Deleting the first or last
matched position and reversing both words
give~\eqref{eq:bilinear-form}--\eqref{eq:form-right-star}. Lemma~\ref{lem:derivations} and induction on word length show that the Serre ideal lies in the radical: every derivative of an ideal element remains in that ideal, whose degree-zero part is zero. Thus the form descends to~\eqref{eq:serre}.
\end{proof}

\begin{corollary}\label{cor:form-strings}
For $u,v\in\Ker\partial_i$ and $n,m\geq0$,
\begin{equation}\label{eq:string-form}
 (f_i^{(n)}u,f_i^{(m)}v)
 =\delta_{nm}\gamma_{i,n}(u,v).
\end{equation}
The corresponding right-string formula holds on $\Ker D_i$.
\end{corollary}
\begin{proof}
By symmetry, assume $n\geq m$. Moving $f_i^{(n)}$ across the pairing and using~\eqref{eq:boson-divided} gives zero when $n>m$, and the scalar
$q_i^{-n(n-1)/2}/[n]_{q_i}!=\gamma_{i,n}$ when $n=m$.
Apply~\eqref{eq:form-right-star} for right strings.
\end{proof}

No nondegeneracy or positivity assertion for this form is assumed. Set
\begin{equation}\label{eq:integer-laurent-ring}
 \R=\kk\cap\mathbb Z((q)),\qquad \Ui_{\Aint}=\Aint\langle f_i^{(n)}:i\in I,\ n\geq0\rangle,
 \qquad \Ui_{\R}=\R\,\Ui_{\Aint}.
\end{equation}

\begin{lemma}\label{lem:arithmetic}
For each $i\in I$,
\begin{equation}\label{eq:arithmetic-properties}
 (\Ui_{\R},\Ui_{\R})\subseteq\R,
 \qquad
 \partial_i\Ui_{\Aint},\te_i\Ui_{\Aint},\tf_i\Ui_{\Aint}\subseteq\Ui_{\Aint}.
\end{equation}
All right-hand analogues hold.
\end{lemma}
\begin{proof}
For $a>0$,
\begin{equation}\label{eq:quantum-integer-inverse}
 [a]_v^{-1}=v^{a-1}\frac{1-v^2}{1-v^{2a}}\in\R
 \quad(v=q_i).
\end{equation}
The pairing of ordinary words is Laurent integral by~\eqref{eq:word-pairing}; divided powers introduce only the factors~\eqref{eq:quantum-integer-inverse}. Derivatives preserve the divided-power form
by~\eqref{eq:boson-divided} and~\eqref{eq:left-derivation}. The projections and string coefficients preserve it by~\eqref{eq:projector-definition}--\eqref{eq:projector}; hence so do the shifts in~\eqref{eq:negative-operators}. Apply $*$ for the right-hand counterparts of~\eqref{eq:arithmetic-properties}.
\end{proof}

An element of $\R\cap\A$ has integral constant term by~\eqref{eq:integer-laurent-ring}.

\subsection{Elementary lattice facts}

Let $V$ be finite dimensional over $\kk$.

\begin{lemma}\label{lem:lattice-facts}
\begin{enumerate}
\item A finite spanning family $w_1,\ldots,w_N$ contains an $\A$-basis of its $\A$-span.
\item If $X\subseteq S\subseteq V$ are finitely generated $\A$-modules and $S=X+qS$, then $S=X$.
\item Suppose $V$ carries a symmetric bilinear form and $c_1,\ldots,c_d$ is an $\A$-basis of a full lattice $L\subset V$ satisfying
\begin{equation}\label{eq:unit-gram}
 ((c_a,c_b))_{a,b}\in I_d+q\operatorname{Mat}_d(\A).
\end{equation}
Then, for every $0\ne x=\sum_a x_ac_a\in V$,
\begin{equation}\label{eq:norm-valuation}
 \val((x,x))=2\min_a\val(x_a),
\end{equation}
and the leading coefficient is positive.
\end{enumerate}
\end{lemma}
\begin{proof}
For \textup{(i)}, let
$W=\operatorname{span}_{\kk}\{w_1,\ldots,w_N\}$ and
$d=\dim_{\kk}W$. The case $d=0$ is immediate.
In a fixed basis of $W$, write $a_j$ for the coordinate
column of $w_j$. Choose
$M=(a_{j_1},\ldots,a_{j_d})$ with $\det M\ne0$
of least valuation among the nonzero $d\times d$ minors
of $(a_1,\ldots,a_N)$.
Writing $w_j=\sum_{a=1}^d c_{aj}w_{j_a}$, Cramer's rule gives
\[
c_{aj}=\frac{\det M_a(a_j)}{\det M}\in\A,
\]
where $M_a(a_j)$ replaces column $a$ of $M$ by $a_j$:
its determinant is zero or, up to sign, a maximal minor
of $(a_1,\ldots,a_N)$.
Hence $\sum_{j=1}^N\A w_j
=\bigoplus_{a=1}^d\A w_{j_a}$.

For \textup{(ii)}, choose generators $s_1,\ldots,s_\ell$
of $S$ and put $\mathbf s=(s_1,\ldots,s_\ell)^{\mathsf T}$.
Since $S=X+qS$, there exist $\mathbf x\in X^\ell$ and
$C\in\operatorname{Mat}_\ell(\A)$ such that
$\mathbf s=\mathbf x+qC\mathbf s$.
As $\det(I_\ell-qC)\in1+q\A\subseteq\A^\times$,
\[
\mathbf s=(I_\ell-qC)^{-1}\mathbf x\in X^\ell.
\]
Hence $S=X$.
	
	For \textup{(iii)}, put
	$a=\min_b\val(x_b)$. By~\eqref{eq:unit-gram},
	\[
	q^{-2a}(x,x)\big|_{q=0}
	=\sum_b\left(q^{-a}x_b\big|_{q=0}\right)^2>0.
	\]
	The nonzero leading coefficients are rational, so their
	squares have positive sum; this proves~\eqref{eq:norm-valuation}.
\end{proof}

Under Lemma~\ref{lem:lattice-facts}\textup{(iii)},
Equation~\eqref{eq:norm-valuation} gives, for every $x\in V$,
\begin{equation}\label{eq:norm-lattice}
 x\in L\Longleftrightarrow(x,x)\in\A,
 \qquad x\in qL\Longleftrightarrow\val((x,x))\geq2.
\end{equation}
For $x=0$, both equivalences follow from $\val(0)=+\infty$.

\begin{lemma}\label{lem:full-word-lattice}
For every $\beta\in Q_+$, the lattice $L_\beta$ in~\eqref{eq:graded-word-sets} is full and finite free.
\end{lemma}
\begin{proof}
There are finitely many lowering words of degree $\beta$. To prove that they span $\Ui_{-\beta}$ over $\kk$, induct on $\height\beta$, starting with $\Ui_0=\kk1$. Every ordinary word of degree $\beta\ne0$ is $f_ix$. Lemma~\ref{lem:boson} gives
\[
 f_ix=\sum_{n\geq0}[n+1]_{q_i}f_i^{(n+1)}x_n
 =\sum_{n\geq0}[n+1]_{q_i}\tf_i^{\,n+1}x_n,
 \qquad \partial_i x_n=0.
\]
Each nonzero $x_n$ has height $\height\beta-n-1$,
so induction proves spanning. Lemma~\ref{lem:lattice-facts}\textup{(i)} proves freeness.
\end{proof}

By~\eqref{eq:word-lattices} and~\eqref{eq:graded-word-sets},
\begin{equation}\label{eq:lattice-recursion}
 L_0=\A1,\qquad
 L_\beta=\sum_{i\in I}\tf_iL_{\beta-\alpha_i}\quad(\beta\ne0).
\end{equation}

\section{Two explicit rank-one models}\label{sec:rank-one}

Fix $i\in I$, put $v=q_i$, and let $t\in\mathbb Z_{\geq0}$. The standard rank-one module $V_v(t)$ has basis $v_{t,r}$, $0\leq r\leq t$, with
\begin{equation}\label{eq:standard-rank-one}
 Fv_{t,r}=[r+1]_vv_{t,r+1},\quad
 Ev_{t,r}=[t-r+1]_vv_{t,r-1},\quad
 Kv_{t,r}=v^{t-2r}v_{t,r}.
\end{equation}
Out-of-range terms are zero. Projection onto the distinct $K$-weights and the nonzero coefficients along the string prove simplicity. Put $v_t=v_{t,0}$, so $v_{t,r}=F^{(r)}v_t$. Write
\begin{equation}\label{eq:theta-gamma}
 \theta_{t,r}=\prod_{a=1}^{r}\frac{1-v^{2(t-a+1)}}{1-v^{2a}},
 \qquad
 \gamma_n=\prod_{a=1}^{n}\frac{1-v^2}{1-v^{2a}}.
\end{equation}
For $0\leq r\leq t$ and $n\geq0$, both factors lie in $1+q\A$.

The infinite model has basis $z_{r,n}$, $0\leq r\leq t$, $n\geq0$, with
\begin{align}
 Fz_{r,n}
 &=[r+1]_v z_{r+1,n}+v^{t-2r}[n+1]_v z_{r,n+1},\label{eq:local-F}\\
 \partial z_{r,n}
 &=v^{1-r}(1-v^{2(t-r+1)})z_{r-1,n}
   +v^{t-2r+1-n}z_{r,n-1}.\label{eq:local-partial}
\end{align}
For $m\in\mathbb Z_{\geq0}$, the finite model has basis $z_{r,n}$, $0\leq r\leq t$, $0\leq n\leq m$, and the same $F$, with
\begin{align}
 Ez_{r,n}
 &=v^{-m+2n}[t-r+1]_v z_{r-1,n}
   +[m-n+1]_v z_{r,n-1},\label{eq:local-E-finite}\\
 Kz_{r,n}&=v^{t+m-2r-2n}z_{r,n}.\label{eq:local-K-finite}
\end{align}
An out-of-range basis vector is zero.
The infinite and finite models satisfy, respectively,
\begin{equation}\label{eq:local-relations}
 \partial F-v^{-2}F\partial=1,
 \qquad
 [E,F]=\frac{K-K^{-1}}{v-v^{-1}},\quad
 KEK^{-1}=v^2E,\quad KFK^{-1}=v^{-2}F.
\end{equation}
Let $Z_t$ and $Z_{t,m}$ be the $\A$-spans of the bases
of the infinite model~\eqref{eq:local-F}--\eqref{eq:local-partial}
and the finite model~\eqref{eq:local-E-finite}--\eqref{eq:local-K-finite},
respectively. On their $\kk$-spans, use the string shifts
of~\eqref{eq:negative-operators} and~\eqref{eq:module-operators},
with $(f_i,\partial_i)$ and $(f_i,e_i)$ replaced by
$(F,\partial)$ and $(F,E)$, respectively.
The required decompositions are constructed in the proof of
Proposition~\ref{prop:local-rule}.

Give both models the grading $\deg z_{r,n}=r+n$.
In common formulas, $(\bullet,Z)$ denotes $(\infty,Z_t)$
or $(m,Z_{t,m})$.

\begin{proposition}\label{prop:local-rule}
	The lattices $Z_t$ and $Z_{t,m}$ are stable under their string
	shifts. In each model, modulo $qZ$,
	\begin{align}
		\tf z_{r,n}&\equiv
		\begin{cases}
			z_{r+1,n},&t-r>n,\\
			z_{r,n+1},&t-r\leq n,
		\end{cases}\label{eq:local-f-rule}\\
		\te z_{r,n}&\equiv
		\begin{cases}
			z_{r-1,n},&t-r\geq n,\\
			z_{r,n-1},&t-r<n
		\end{cases}.\label{eq:local-e-rule}
	\end{align}
\end{proposition}
\begin{proof}
	Define diagonal bilinear forms by
	\begin{align}
		\langle z_{r,n},z_{s,l}\rangle_\infty
		&=\delta_{rs}\delta_{nl}(1-v^2)^r\theta_{t,r}\gamma_n,
		\label{eq:diagonal-infinite}\\
		\langle z_{r,n},z_{s,l}\rangle_m
		&=\delta_{rs}\delta_{nl}\theta_{t,r}\theta_{m,n}.
		\label{eq:diagonal-finite}
	\end{align}
	Their diagonal entries lie in $1+q\A$ by~\eqref{eq:theta-gamma}.
	Applying Lemma~\ref{lem:lattice-facts}\textup{(iii)} to finite
	coordinate subspaces gives
	\begin{equation}\label{eq:local-norm-detection}
		\val\!\left(
		\left\langle\sum a_{r,n}z_{r,n},
		\sum a_{r,n}z_{r,n}\right\rangle_\bullet
		\right)=2\min_{r,n}\val(a_{r,n})
	\end{equation}
	for every nonzero finite sum. The ratios
	in~\eqref{eq:theta-gamma} and the
	actions~\eqref{eq:local-F}--\eqref{eq:local-K-finite} give
	\begin{equation}\label{eq:local-adjoints}
		\langle Fx,y\rangle_\infty=\langle x,\partial y\rangle_\infty,
		\qquad
		\langle Fx,y\rangle_m=\langle x,v^{-1}KEy\rangle_m.
	\end{equation}
	
	For $0\leq k\leq t$, put
	\begin{equation}\label{eq:highest-infinite}
		p_k^\infty=
		\sum_{a=0}^{k}
		\frac{(-1)^a v^{a(t-k+1)}}
		{\prod_{b=0}^{a-1}(1-v^{2(t-b)})}
		z_{a,k-a},
	\end{equation}
	and, for $0\leq k\leq\min(t,m)$, put
	\begin{equation}\label{eq:highest-finite}
		p_k^m=
		\sum_{a=0}^{k}(-1)^a v^{a(t-k+1)}
		\frac{\prod_{b=0}^{a-1}(1-v^{2(m-k+b+1)})}
		{\prod_{b=0}^{a-1}(1-v^{2(t-b)})}
		z_{a,k-a}.
	\end{equation}
	All exponents in the products are positive. For the coefficients
	$c_a^\bullet$ in~\eqref{eq:highest-infinite}--\eqref{eq:highest-finite},
	\[
	\frac{c_{a+1}^\infty}{c_a^\infty}
	=-\frac{v^{t-k+1}}{1-v^{2(t-a)}},\qquad
	\frac{c_{a+1}^m}{c_a^m}
	=-v^{t-k+1}\frac{1-v^{2(m-k+a+1)}}{1-v^{2(t-a)}}
	\quad(0\leq a<k).
	\]
	These ratios cancel the interior coefficients under
	$\partial$ or $E$, and the boundary terms vanish.
	Since $t-k+1>0$,
	\begin{equation}\label{eq:highest-properties}
		\partial p_k^\infty=0,\qquad Ep_k^m=0,\qquad
		Kp_k^m=v^{t+m-2k}p_k^m,\qquad
		p_k^\bullet\equiv z_{0,k}\pmod{qZ}.
	\end{equation}
	Hence $\langle p_k^\bullet,p_k^\bullet\rangle_\bullet\in1+q\A$.
	
	For $N\geq k$, put $g_{N,k}^\bullet=F^{(N-k)}p_k^\bullet$;
	in the finite model put $T=t+m-2k$.
	Equations~\eqref{eq:highest-properties} and~\eqref{eq:local-relations}
	give, for $l\geq1$,
	\begin{equation}\label{eq:finite-string-E}
		\partial F^{(l)}p_k^\infty=v^{1-l}F^{(l-1)}p_k^\infty,
		\qquad
		EF^{(l)}p_k^m=[T-l+1]_vF^{(l-1)}p_k^m.
	\end{equation}
	By~\eqref{eq:local-adjoints}, the successive norm factors are
	\[
	\frac{v^{1-l}}{[l]_v}=\frac{1-v^2}{1-v^{2l}},\qquad
	\frac{v^{T-2l+1}[T-l+1]_v}{[l]_v}
	=\frac{1-v^{2(T-l+1)}}{1-v^{2l}}.
	\]
	Thus
	\begin{align}
		\langle g_{N,k}^\infty,g_{N,k}^\infty\rangle_\infty
		&=\gamma_{N-k}\langle p_k^\infty,p_k^\infty\rangle_\infty,
		\label{eq:norm-string-infinite}\\
		\langle g_{N,k}^m,g_{N,k}^m\rangle_m
		&=\theta_{T,N-k}\langle p_k^m,p_k^m\rangle_m,
		\label{eq:norm-string-finite}
	\end{align}
	for $N\geq k$ in~\eqref{eq:norm-string-infinite} and
	$k\leq N\leq k+T$ in~\eqref{eq:norm-string-finite}.
	These norms lie in $1+q\A$, so~\eqref{eq:local-norm-detection}
	gives $g_{N,k}^\bullet\in Z$ in the stated ranges.
	At $l=T+1$,~\eqref{eq:finite-string-E}
	and~\eqref{eq:local-adjoints} give zero norm; hence
	\eqref{eq:local-norm-detection} yields
	\begin{equation}\label{eq:finite-string-end}
		F^{(T+1)}p_k^m=0.
	\end{equation}
	
	Let $A$ and $B$ be the first and second summands
	of~\eqref{eq:local-F}, respectively.
	Since $BA=v^{-2}AB$, the quantum binomial formula gives,
	for $l\geq0$,
	\begin{equation}\label{eq:local-divided-expansion}
		F^{(l)}z_{a,b}
		=\sum_{\substack{c,d\geq0\\c+d=l}}
		v^{d(t-2a-c)}
		\qbinom{a+c}{c}{v}\qbinom{b+d}{d}{v}
		z_{a+c,b+d}.
	\end{equation}
	For fixed $N\geq0$, take $0\leq k\leq\min(N,t)$ in the
	infinite model and $0\leq k\leq\min(t,m,N,t+m-N)$ in the
	finite model, and put
	\begin{equation}\label{eq:leading-position}
		r_*=\min(N,t)-k,\qquad n_*=N-r_*.
	\end{equation}
	By~\eqref{eq:q-integers},
	$\qbinom{b}{a}{v}\in v^{-a(b-a)}(1+q\A)$ for $0\leq a\leq b$.
	The $a=0$ term of~\eqref{eq:highest-infinite}
	or~\eqref{eq:highest-finite} contributes $1$ to the
	$z_{r_*,n_*}$ coordinate if $N\leq t$, and
	$v^{k(N-t)}\qbinom{k+N-t}{N-t}{v}\in1+q\A$ if $N\geq t$.
	For a contributing term with $a>0$, set
	$c=r_*-a$ and $d=N-r_*-k+a$.
	Combining~\eqref{eq:highest-infinite}--\eqref{eq:highest-finite}
	with~\eqref{eq:local-divided-expansion}, its lowest $v$-exponent is
	\[
	a(t-k+1)+d(t-2a-c)-ac-d(k-a)
	=
	\begin{cases}
		a(2t+1-2N+a),&N\leq t,\\
		a(a+1),&N\geq t,
	\end{cases}
	>0.
	\]
	The target coordinate therefore has constant term $1$.
	Since $g_{N,k}^\bullet\in Z$ and its norm has constant term $1$,
	\eqref{eq:diagonal-infinite}--\eqref{eq:diagonal-finite}
	imply that the squares of the other rational coordinate
	constants sum to zero. Thus
	\begin{equation}\label{eq:local-leading-basis}
		g_{N,k}^\bullet\equiv z_{r_*,n_*}\pmod{qZ}.
	\end{equation}
	
	The map $k\mapsto r_*$ parametrizes $0\leq r\leq\min(N,t)$
	in the infinite model and $\max(0,N-m)\leq r\leq\min(N,t)$
	in the finite model. Hence~\eqref{eq:local-leading-basis}
	gives a square transition matrix congruent to a permutation
	matrix modulo $q$, and the $g_{N,k}^\bullet$ form an $\A$-basis
	in each degree.
	
	It  follows from \eqref{eq:finite-string-E} that $\partial g_{N,k}^\infty
	=v^{1-(N-k)}g_{N-1,k}^\infty\ne0$ for $N>k$, whereas, in the finite model, we have
	$$
	Eg_{N,k}^m
	=[T-(N-k)+1]_v\,g_{N-1,k}^m\ne0
	\qquad(k<N\leq k+T),
	$$
	since $1\leq N-k\leq T$.  Together with $p_k^\bullet=g_{k,k}^\bullet$, $\partial p_k^\infty=0$, $Ep_k^m=0$
	and the fact that the $g_{N-1,k}^\bullet$ are distinct basis
	vectors, this gives, degreewise,
	$$
	\Ker\partial\cap (Z_t)_N
	=
	\begin{cases}
		\A p_N^\infty,&0\leq N\leq t,\\
		0,&N>t,
	\end{cases}
	$$
	$$
	\Ker E\cap (Z_{t,m})_N
	=
	\begin{cases}
		\A p_N^m,&0\leq N\leq\min(t,m),\\
		0,&\text{otherwise}.
	\end{cases}
	$$
	
	Moreover, we have
	$$
	(Z_t)_N
	=
	\bigoplus_{0\leq k\leq\min(N,t)}
	\A F^{(N-k)}p_k^\infty,\quad 
	(Z_{t,m})_N
	=
	\bigoplus_{0\leq k\leq\min(t,m,N,t+m-N)}
	\A F^{(N-k)}p_k^m.
	$$

	Hence the string decompositions exist and are unique, and $\tf g_{N,k}^\bullet=g_{N+1,k}^\bullet$, $\te g_{N,k}^\bullet=g_{N-1,k}^\bullet$, with $g_{N,k}^\bullet=0$ outside the corresponding string range.
	Thus $Z_t$ and $Z_{t,m}$ are stable under their string shifts.

	In~\eqref{eq:leading-position},
	$t-r_*>n_*\Longleftrightarrow N<t$ and
	$t-r_*\geq n_*\Longleftrightarrow N\leq t$.
	The shifts $N\mapsto N\pm1$ and~\eqref{eq:local-leading-basis}
	give~\eqref{eq:local-f-rule}--\eqref{eq:local-e-rule}.
	At $N=k$, $(r_*,n_*)=(0,k)$ with $k\leq t$;
	at the finite endpoint $N=t+m-k$,
	$(r_*,n_*)=(t-k,m)$ with $k\leq m$.
	The prescribed out-of-range vectors are therefore zero.
\end{proof}

The nonzero arrows in~\eqref{eq:local-f-rule}--\eqref{eq:local-e-rule}
are mutually inverse.

For a rank-one module $M$, put $M_s=\{x\in M:Kx=v^s x\}$ for $s\in\mathbb Z$. An admissible string expansion of $x\in M_s$ is a finite expression
\begin{equation}\label{eq:canonical-rank-one-string}
 x=\sum_{r\geq0}F^{(r)}x_r,
 \qquad x_r\in\Ker E\cap M_{s+2r},
 \qquad x_r=0\quad\text{unless }r\leq s+2r.
\end{equation}
Whenever $M=\bigoplus_s M_s$ and these expansions exist uniquely, define its string shifts by
\begin{equation}\label{eq:rank-one-string-shifts}
 \te x=\sum_{r\geq1}F^{(r-1)}x_r,
 \qquad
 \tf x=\sum_{r\geq0}F^{(r+1)}x_r.
\end{equation}

We use the tensor action
\begin{equation}\label{eq:coproduct-rank-one}
 \Delta(F)=F\otimes1+K\otimes F,\qquad
 \Delta(E)=E\otimes K^{-1}+1\otimes E,\qquad
 \Delta(K)=K\otimes K,
\end{equation}
with tensor unit $V_v(0)$.

\begin{corollary}\label{cor:rank-one-semisimple}
	Finite tensor products of the $V_v(t)$ and quotients of
	algebraic direct sums of standard simples are direct sums
	of standard simple rank-one modules.
	Every weight vector in such a direct sum has a unique
	admissible expansion~\eqref{eq:canonical-rank-one-string}.
	Module homomorphisms between such direct sums commute with
	the string shifts~\eqref{eq:rank-one-string-shifts}.
\end{corollary}
\begin{proof}
	Under $z_{r,n}=v_{t,r}\otimes v_{m,n}$,
	\eqref{eq:coproduct-rank-one} gives the finite model.
	Equations~\eqref{eq:highest-properties},
	\eqref{eq:finite-string-E}, \eqref{eq:finite-string-end}
	and~\eqref{eq:local-leading-basis} give
	\[
	V_v(t)\otimes V_v(m)
	\cong\bigoplus_{k=0}^{\min(t,m)}V_v(t+m-2k).
	\]
	Iteration proves the tensor-product assertion.
	
	Let $Q$ be a quotient of an algebraic direct sum of standard
	simples, and let $S_a$ be the images of its summands.
	Then $Q=\sum_a S_a$, and every nonzero $S_a$ is standard simple.
	By Zorn's lemma, choose a maximal direct sum $D$ of nonzero
	images. Since $S_a\cap D\in\{0,S_a\}$, maximality gives
	$S_a\subseteq D$ for every $a$. Thus $Q=D$.
	
	Let $M$ be an algebraic direct sum of standard simples.
	By~\eqref{eq:standard-rank-one}, each summand $V_v(T)$ has
	$\Ker E=\kk v_T$ and $F^{(r)}v_T=v_{T,r}\ne0$
	for $0\leq r\leq T$. Taking direct sums gives
	\[
	M_s=\bigoplus_{\substack{r\geq0\\r\leq s+2r}}
	F^{(r)}(\Ker E\cap M_{s+2r}),
	\]
	and $F^{(r)}$ is injective on $\Ker E\cap M_{s+2r}$
	whenever $0\leq r\leq s+2r$.
	Finite support therefore gives the unique admissible
	expansion~\eqref{eq:canonical-rank-one-string}.
	
	For a module homomorphism $\phi:M\to M'$ between such sums,
	$\phi(x)=\sum_rF^{(r)}\phi(x_r)$ is admissible, since
	$\phi(x_r)\in\Ker E\cap M'_{s+2r}$ and the vanishing
	conditions are preserved.
	Uniqueness and~\eqref{eq:rank-one-string-shifts} yield
	$\phi\te=\te\phi$ and $\phi\tf=\tf\phi$.
\end{proof}

\section{The right-primitive adjoint module}\label{sec:double}

Fix $i$, put $v=q_i$, $D=D_i$, and set $N_i=\Ker D_i$. For homogeneous $x\in N_i$ with $s=s_i(x)$, define
\begin{equation}\label{eq:adjoint-definition}
 \adK_i x=v^s x,\qquad
 \adF_i x=f_ix-v^sxf_i,\qquad
 \adE_i x=\frac{v^{-s-1}}{1-v^2}\partial_i x.
\end{equation}
When these maps give $N_i$ a rank-one module structure, denote it by $N_i^{\mathrm{ad}}$.

\begin{lemma}\label{lem:adjoint-module}
	The operators~\eqref{eq:adjoint-definition} preserve $N_i$
	and define an integrable rank-one module $N_i^{\mathrm{ad}}$.
	Each component of fixed multidegree outside $i$ is a finite
	direct sum of standard simple rank-one modules.
\end{lemma}
\begin{proof}
	Since $N_i$ is graded, $\adK_i^{\pm1}N_i=N_i$.
	For homogeneous $x\in N_i$,
	\eqref{eq:left-derivation}, \eqref{eq:right-derivation}
	and~\eqref{eq:left-right-commute} give
	\begin{align}
		D\adF_i x&=D\adE_i x=0,\notag\\
		\partial_i\adF_i x
		&=v^{-2}\adF_i\partial_i x+(1-v^{2s})x.
		\label{eq:adjoint-partial-relation}
	\end{align}
	Using the degree shifts in~\eqref{eq:adjoint-definition},
	\eqref{eq:adjoint-partial-relation} gives
	\begin{equation}\label{eq:adjoint-relations}
		[\adE_i,\adF_i]x=[s]_v x,\qquad
		\adK_i\adE_i\adK_i^{-1}=v^2\adE_i,\quad
		\adK_i\adF_i\adK_i^{-1}=v^{-2}\adF_i.
	\end{equation}
	For homogeneous $x,y\in N_i$,
	\begin{align}
		\adF_i(xy)&=(\adF_i x)y+v^{s_i(x)}x\adF_i y,
		\label{eq:adjoint-Leibniz-F}\\
		\adE_i(xy)&=v^{-s_i(y)}(\adE_i x)y+x\adE_i y.
		\label{eq:adjoint-Leibniz-E}
	\end{align}
	Induction using~\eqref{eq:adjoint-definition} and
	$v^a[r+1-a]_v+v^{a-r-1}[a]_v=[r+1]_v$ gives
	\begin{equation}\label{eq:adjoint-divided}
		\adF_i^{(r)}x
		=\sum_{a=0}^r(-1)^av^{a(s-r+1)}
		f_i^{(r-a)}xf_i^{(a)}
		\qquad(r\geq0).
	\end{equation}
	
	For $j\ne i$, put $t=-a_{ij}$.
	The vector $f_j\in N_i$ is highest of weight $t$ and nonzero,
	since the Serre ideal has no degree-one part.
	Equation~\eqref{eq:adjoint-divided} gives
	$\adF_i^{(t+1)}f_j=(-1)^{t+1}S_{ij}=0$.
	For $0\leq r\leq t$,~\eqref{eq:adjoint-relations} yields
	\[
	\adE_i^r\adF_i^{(r)}f_j
	=\left(\prod_{a=1}^r[t-r+a]_v\right)f_j\ne0.
	\]
	The distinct weights and~\eqref{eq:adjoint-relations}
	identify $W_j=\sum_{r=0}^t\kk\adF_i^{(r)}f_j$ with $V_v(t)$.
	
	Let $C$ be the unital subalgebra generated by the $W_j$
	for $j\ne i$.
	By~\eqref{eq:right-derivation}, $C\subseteq N_i$;
	\eqref{eq:adjoint-Leibniz-F}--\eqref{eq:adjoint-Leibniz-E}
	make it stable under the adjoint operators.
	For homogeneous $c\in C$,
	\[
	f_i(c f_i^{(n)})
	=(\adF_i c)f_i^{(n)}
	+v^{s_i(c)}[n+1]_v c f_i^{(n+1)}
	\qquad(n\geq0).
	\]
	Since $f_j\in C$ for $j\ne i$,
	$\sum_{n\geq0}Cf_i^{(n)}$ is a left ideal containing $1$,
	hence equals $\Ui$.
	Right-string uniqueness in Lemma~\ref{lem:boson} gives
	\begin{equation}\label{eq:primitive-generated}
		C=N_i,\qquad
		\Ui=\bigoplus_{n\geq0}N_i f_i^{(n)}.
	\end{equation}
	
	Fix $\beta\in\sum_{j\ne i}\mathbb Z_{\geq0}\alpha_j$
	and put $\ell=\height\beta$.
	By~\eqref{eq:adjoint-definition},
	\eqref{eq:primitive-generated} and
	\eqref{eq:adjoint-Leibniz-F}--\eqref{eq:adjoint-Leibniz-E},
	multiplication gives a surjective homomorphism
	for~\eqref{eq:coproduct-rank-one}:
	\[
	\bigoplus_{\substack{(j_1,\ldots,j_\ell)\in(I\setminus\{i\})^\ell\\
			\alpha_{j_1}+\cdots+\alpha_{j_\ell}=\beta}}
	W_{j_1}\otimes\cdots\otimes W_{j_\ell}
	\twoheadrightarrow
	\bigoplus_{n\geq0}
	\bigl(N_i\cap\Ui_{-\beta-n\alpha_i}\bigr).
	\]
	The source is finite dimensional, so
	Corollary~\ref{cor:rank-one-semisimple} gives the required
	finite decomposition. For $\beta=0$, the empty tensor product
	maps onto $\kk1\cong V_v(0)$.
	The algebraic direct sum of these components is $N_i$,
	hence $N_i^{\mathrm{ad}}$ is integrable.
\end{proof}

For $\gamma\in Q_+$, define
$H_{i,\gamma}=\Ui_{-\gamma}\cap\Ker\partial_i\cap\Ker D_i$
and $t_\gamma=-\langle h_i,\gamma\rangle$.
Set $H_{i,\gamma}=0$ for $\gamma\notin Q_+$.
By Lemma~\ref{lem:adjoint-module},
$H_{i,\gamma}\ne0$ implies $t_\gamma\geq0$.

For $\beta\in Q_+$, $r,n\in\mathbb Z_{\geq0}$ and
$h\in H_{i,\beta-(r+n)\alpha_i}$, put
\begin{equation}\label{eq:double-string-data}
	t_{\beta;r,n}=-\langle h_i,\beta-(r+n)\alpha_i\rangle,
	\qquad
	z_{r,n}(h)=\adF_i^{(r)}h f_i^{(n)}.
\end{equation}
For integers $0\leq r\leq t$, put
$\eta_{t,r}=(1-v^2)^r\theta_{t,r}\in1+q\A$,
with $\theta_{t,r}$ and $\gamma_n$ as
in~\eqref{eq:theta-gamma}.

\begin{proposition}\label{prop:double}
	For every $\beta\in Q_+$ and $x\in\Ui_{-\beta}$, there is a
	unique finite decomposition
	\begin{equation}\label{eq:double-decomposition}
		x=\sum_{\substack{r,n\geq0\\r\leq t_{\beta;r,n}}}
		z_{r,n}(h_{r,n}),\qquad
		h_{r,n}\in H_{i,\beta-(r+n)\alpha_i}.
	\end{equation}
	For fixed $\beta$, the summands indexed by distinct $(r,n)$
	in~\eqref{eq:double-decomposition} are orthogonal.
	For $\gamma\in Q_+$ with $t_\gamma\geq0$,
	$h,k\in H_{i,\gamma}$, $0\leq r\leq t_\gamma$ and $n\geq0$,
	\begin{equation}\label{eq:double-pairing}
		(z_{r,n}(h),z_{r,n}(k))
		=\eta_{t_\gamma,r}\gamma_n(h,k).
	\end{equation}
	If $x\in\Ui_{\R}$, then every $h_{r,n}\in\Ui_{\R}$.
\end{proposition}

\begin{proof}
	Combine~\eqref{eq:primitive-generated} with the adjoint string
	decomposition from Lemma~\ref{lem:adjoint-module} and
	Corollary~\ref{cor:rank-one-semisimple}.
	Both decompositions are unique, and nonzero terms require
	$\beta-(r+n)\alpha_i\in Q_+$, which permits only finitely many
	pairs $(r,n)$.
	
	For homogeneous $a,b\in N_i$ and $h\in H_{i,\gamma}$ with
	$t=t_\gamma\geq0$, equations~\eqref{eq:bilinear-form},
	\eqref{eq:form-right-star}, \eqref{eq:adjoint-definition}
	and~\eqref{eq:adjoint-relations} give
	\begin{equation}\label{eq:adjoint-adjointness}
		\begin{gathered}
			(\adF_i a,b)=(a,\partial_i b),\qquad
			\partial_i\adF_i^{(r)}h
			=v^{1-r}(1-v^{2(t-r+1)})\adF_i^{(r-1)}h
			\quad(0\leq r\leq t).
		\end{gathered}
	\end{equation}
	For $h\in H_{i,\gamma}$, $k\in H_{i,\delta}$ and $r>s\geq0$,
	\[
	(\adF_i^{(r)}h,\adF_i^{(s)}k)
	=\frac{(h,\partial_i^r\adF_i^{(s)}k)}{[r]_v!}=0.
	\]
	For $h,k\in H_{i,\gamma}$ and $0\leq r\leq t$, iteration gives
	\[
	(\adF_i^{(r)}h,\adF_i^{(r)}k)
	=\left(\prod_{a=1}^{r}
	\frac{v^{1-a}(1-v^{2(t-a+1)})}{[a]_v}\right)(h,k)
	=\eta_{t,r}(h,k).
	\]
	Symmetry and the right-string version of~\eqref{eq:string-form}
	give orthogonality and~\eqref{eq:double-pairing}.
	
	For integrality, Lemma~\ref{lem:arithmetic} and the right
	version of~\eqref{eq:projector} extract the right-string
	coefficients in $\Ui_{\R}\cap N_i$.
	Since $(1-v^2)^{-1}\in\R$,
	\eqref{eq:adjoint-definition} and~\eqref{eq:adjoint-divided}
	show that $\adE_i$ and all $\adF_i^{(r)}$ preserve
	$\Ui_{\R}\cap N_i$.
	For a nonzero homogeneous coefficient
	$u=\sum_{r=0}^B\adF_i^{(r)}h_r$ of adjoint weight $a$ with
	$h_B\ne0$,~\eqref{eq:adjoint-relations} gives
	\begin{equation}\label{eq:adjoint-extraction}
		\adE_i^Bu
		=\left(\prod_{l=1}^B[a+B+l]_v\right)h_B.
	\end{equation}
	Admissibility gives $a+B\geq0$, so
	\eqref{eq:quantum-integer-inverse} makes the scalar
	in~\eqref{eq:adjoint-extraction} invertible in $\R$ and
	yields $h_B\in\Ui_{\R}$.
	Subtract $\adF_i^{(B)}h_B$ and descend; for $B=0$ the
	product is $1$.
\end{proof}

By~\eqref{eq:grading} and~\eqref{eq:double-string-data}, each nonzero coefficient in~\eqref{eq:double-decomposition} satisfies
\begin{equation}\label{eq:height-bound}
 \height h_{r,n}=\height\beta-r-n.
\end{equation}

\begin{corollary}\label{cor:local-in-U}
	For $\gamma\in Q_+$ and $0\ne h\in H_{i,\gamma}$, the vectors
	$z_{r,n}(h)$, $0\leq r\leq t_\gamma$ and $n\geq0$, form the
	infinite model~\eqref{eq:local-F}--\eqref{eq:local-partial}
	under left multiplication by $f_i$ and the derivation
	$\partial_i$.
	On their span, $\te_i,\tf_i$ coincide with the local string
	shifts of Proposition~\ref{prop:local-rule}.
\end{corollary}
\begin{proof}
	Equations~\eqref{eq:adjoint-definition},
	\eqref{eq:adjoint-adjointness}, \eqref{eq:left-derivation}
	and~\eqref{eq:boson-divided}
	give~\eqref{eq:local-F}--\eqref{eq:local-partial}.
	Degreewise uniqueness in~\eqref{eq:double-decomposition}
	gives linear independence.
	The projector~\eqref{eq:projector-definition} and coefficient
	extraction~\eqref{eq:projector} preserve their span.
	Thus~\eqref{eq:negative-operators} gives the same string shifts.
\end{proof}

For $0\ne h\in H_{i,\gamma}$ and $t=t_\gamma$, define
\begin{equation}\label{eq:local-lattice-image}
 Z(h)=\bigoplus_{r=0}^t\bigoplus_{n\geq0}\A z_{r,n}(h),
 \qquad Z(h)_\beta=Z(h)\cap\Ui_{-\beta}.
\end{equation}
Set $Z(0)=0$.

\section{A height induction on the negative half}\label{sec:induction}

We prove Theorem~\ref{thm:main}\textup{(i)} by height. The assertions at height $0$ follow from $L_0=\A1$, $(1,1)=1$, $1^*=1$, and $\te_i1=0$. Fix $H>0$ and assume the crystal-basis assertions, including nonvanishing of word residues, below height $H$, together with
\begin{equation}\label{eq:induction-hypothesis}
 L_\gamma^*=L_\gamma,\quad B_\gamma^*=B_\gamma,\qquad
 (L_\gamma,L_\gamma)\subseteq\A,\qquad
 (b,b')_0=\delta_{bb'}.
\end{equation}
The operator assertions concern arrows whose endpoints have height less than $H$.
Choose a lowering-word lift $u_b$ of each such $b$. Lemma~\ref{lem:full-word-lattice} and Lemma~\ref{lem:lattice-facts}\textup{(ii)} give
\begin{equation}\label{eq:lower-lifts-basis}
 L_\gamma=\bigoplus_{b\in B_\gamma}\A u_b,
 \qquad ((u_b,u_{b'}))_{b,b'\in B_\gamma}
 \in I_{|B_\gamma|}+q\operatorname{Mat}_{|B_\gamma|}(\A).
\end{equation}
Indeed, the residues form a basis, so their lifts generate by Nakayama and their number is $\rank_{\A} L_\gamma$. Equation~\eqref{eq:norm-lattice} now gives, for $\gamma\in Q_+$ of height less than $H$ and $x\in\Ui_{-\gamma}$,
\begin{equation}\label{eq:lower-norm-test}
 x\in L_\gamma\Longleftrightarrow(x,x)\in\A,
 \qquad x\in qL_\gamma\Longleftrightarrow\val((x,x))\geq2.
\end{equation}
For $x\ne0$, its norm has positive leading coefficient and even valuation; for $x=0$, the second equivalence uses $\val(0)=+\infty$.

Fix $\beta\in Q_+$ with $\height\beta=H$, and put
\begin{equation}\label{eq:XY-definitions}
 X_\beta=\sum_{j\in I}\tf_jL_{\beta-\alpha_j},
 \qquad Y_\beta=\sum_{j\in I}\tf_j^*L_{\beta-\alpha_j},
 \qquad S_\beta=X_\beta+Y_\beta.
\end{equation}
By~\eqref{eq:lattice-recursion}, $X_\beta=L_\beta$.
The lattices $X_\beta,Y_\beta,S_\beta$
in~\eqref{eq:XY-definitions} are finite and full by
Lemma~\ref{lem:full-word-lattice},
Lemma~\ref{lem:lattice-facts}\textup{(i)}, and the
lower-height star invariance in~\eqref{eq:induction-hypothesis},
which gives
\begin{equation}\label{eq:XY-star}
 X_\beta^*=Y_\beta,\qquad Y_\beta^*=X_\beta,\qquad S_\beta^*=S_\beta.
\end{equation}
For each chosen color $i$, double-string notation uses $v=q_i$ and the factors $\gamma_n$ of~\eqref{eq:theta-gamma}.

\subsection{Lower-height double strings}

\begin{lemma}\label{lem:lower-double}
Let $i\in I$, $\gamma\in Q_+$ with $\height\gamma<H$, and $u\in L_\gamma$. In~\eqref{eq:double-decomposition},
$h_{r,n}\in L_{\gamma-(r+n)\alpha_i}$ and
$z_{r,n}(h_{r,n})\in L_\gamma$. If $u\in\mathcal W(1)$, exactly one coefficient $h=h_{r,n}$ satisfies
\begin{equation}\label{eq:unique-lower-position}
 \begin{gathered}
 u\equiv z_{r,n}(h)\pmod{qL_\gamma},\quad(h,h)\in1+q\A,\quad
 h\in H_{i,\gamma-(r+n)\alpha_i}\cap L_{\gamma-(r+n)\alpha_i}\cap\Ui_{\R}.
 \end{gathered}
\end{equation}
All other summands lie in $qL_\gamma$.
\end{lemma}
\begin{proof}
	The case $u=0$ is immediate. Assume $u\ne0$.
	For the finite decomposition~\eqref{eq:double-decomposition},
	Proposition~\ref{prop:double} gives
	\begin{equation}\label{eq:lower-norm-sum}
		(u,u)=\sum_{r,n}
		\eta_{t_{\gamma;r,n},r}\gamma_n(h_{r,n},h_{r,n}).
	\end{equation}
	By~\eqref{eq:height-bound}, every nonzero coefficient has
	height less than $H$, so its norm has positive leading
	coefficient and even valuation by~\eqref{eq:lower-norm-test}.
	Since $\eta_{t_{\gamma;r,n},r}\gamma_n\in1+q\A$,
	\[
	0\leq\val((u,u))
	=\min_{h_{r,n}\ne0}\val((h_{r,n},h_{r,n})).
	\]
	
	Thus~\eqref{eq:double-pairing} and~\eqref{eq:lower-norm-test}
	give $h_{r,n}\in L_{\gamma-(r+n)\alpha_i}$ and
	$z_{r,n}(h_{r,n})\in L_\gamma$.

	Now suppose $u\in\mathcal W(1)$. Lemma~\ref{lem:arithmetic}
	and Proposition~\ref{prop:double} give $u\in\Ui_{\Aint}$,
	$h_{r,n}\in\Ui_{\R}$ and
	$(h_{r,n},h_{r,n})\in\R\cap\A$.
	Set $c_{r,n}=\left.(h_{r,n},h_{r,n})\right|_{q=0}$.
	By positivity,~\eqref{eq:lower-norm-sum} and the induction
	hypothesis,
	\[
	c_{r,n}\in\mathbb Z_{\geq0},
	\qquad
	\sum_{r,n}c_{r,n}=\left.(u,u)\right|_{q=0}=1.
	\]
	
	Hence there is a unique $(r_0,n_0)$ with $c_{r_0,n_0}=1$.
	For $(r,n)\ne(r_0,n_0)$, we have $c_{r,n}=0$; hence
	evenness and~\eqref{eq:double-pairing} give
	$\val\bigl((z_{r,n}(h_{r,n}),z_{r,n}(h_{r,n}))\bigr)
	=\val((h_{r,n},h_{r,n}))\geq2$.
	
	Therefore $z_{r,n}(h_{r,n})\in qL_\gamma$
	by~\eqref{eq:lower-norm-test}, and $h=h_{r_0,n_0}$
	satisfies~\eqref{eq:unique-lower-position}.
\end{proof}

\begin{remark}\label{rem:highest-not-basis}
	The coefficient $h$ in~\eqref{eq:unique-lower-position}
	need not be a chosen word lift. Its membership in the
	indicated highest-vector space, its lattice membership,
	and its unit norm suffice for
	Lemmas~\ref{lem:local-in-S} and~\ref{lem:recovery}.
\end{remark}

\subsection{The current-height error lattice}

\begin{lemma}\label{lem:local-in-S}
	Let $i\in I$, $\gamma\in Q_+$ with $\height\gamma<H$,
	and $h\in H_{i,\gamma}\cap L_\gamma$.
	Assume that $\beta=\gamma+N\alpha_i$ for some
	$N\in\mathbb Z_{>0}$ and that $\height\beta=H$.
	Then $Z(h)_\beta\subseteq S_\beta$, where $Z(h)$
	is defined in~\eqref{eq:local-lattice-image}.
\end{lemma}
\begin{proof}
The case $h=0$ follows from $Z(0)=0$. For $h\ne0$, put $t=t_\gamma$. If $0\leq r\leq t$, $r+n=N$, and $n>0$, then
\begin{equation}\label{eq:local-positive-right}
 z_{r,n}(h)=\tf_i^*z_{r,n-1}(h)\in Y_\beta.
\end{equation}
The predecessor has height $H-1$ and regular norm by~\eqref{eq:double-pairing}, so belongs to its lattice by~\eqref{eq:lower-norm-test}.
If $n=0$, then $0<r=N\leq t$, and the same argument puts $z_{r-1,0}(h)$ in its lower lattice. Proposition~\ref{prop:local-rule} and Corollary~\ref{cor:local-in-U} give the homogeneous expansion
\[
 \tf_i z_{r-1,0}(h)=a\,z_{r,0}(h)+\sum_{s=1}^{r}a_s z_{r-s,s}(h),
 \qquad a\in1+q\A,\quad a_s\in q\A.
\]
The left side belongs to $X_\beta$, and the terms with $s>0$ belong to $Y_\beta$ by~\eqref{eq:local-positive-right}. Since $a$ is a unit, $z_{r,0}(h)\in S_\beta$.
\end{proof}

\begin{lemma}\label{lem:raising-on-Y}
For every $i\in I$,
\begin{equation}\label{eq:raising-Y}
 \te_iY_\beta\subseteq L_{\beta-\alpha_i}.
\end{equation}
\end{lemma}
\begin{proof}
It suffices to take $y=\tf_j^*u$ with $u\in L_{\beta-\alpha_j}$. For $i\ne j$,~\eqref{eq:kashiwara-commute} gives
\begin{equation}\label{eq:raising-Y-different}
 \te_i y=\tf_j^*\te_i u\in L_{\beta-\alpha_i},
\end{equation}
since both operations on the right occur below height $H$.
For $i=j$, Lemma~\ref{lem:lower-double} puts each highest coefficient of $u$ in its lower lattice. Right lowering sends $z_{r,n}(h)$ to $z_{r,n+1}(h)$, and Proposition~\ref{prop:local-rule}, transported by Corollary~\ref{cor:local-in-U}, sends this under $\te_i$ into $Z(h)_{\beta-\alpha_i}$. Every coordinate there belongs to $L_{\beta-\alpha_i}$ by~\eqref{eq:double-pairing} and~\eqref{eq:lower-norm-test}. Summing proves the assertion.
\end{proof}

\subsection{Raising and recovery}
For the fixed lifts in~\eqref{eq:lower-lifts-basis}, put
$\mathcal G_\beta^R=\{\tf_j^*u_b:j\in I,\ b\in B_{\beta-\alpha_j}\}$.
This finite family generates $Y_\beta$ over $\A$ by~\eqref{eq:XY-definitions}.

\begin{lemma}\label{lem:recovery}
For $y\in\mathcal G_\beta^R$:
\begin{enumerate}
\item $\te_i y+qL_{\beta-\alpha_i}\in B_{\beta-\alpha_i}\cup\{0\}$ for every $i\in I$;
\item if $\te_i y\notin qL_{\beta-\alpha_i}$, then
\begin{equation}\label{eq:recovery-error}
 y-\tf_i\te_i y\in qS_\beta;
\end{equation}
\item at least one $i\in I$ satisfies $\te_i y\notin qL_{\beta-\alpha_i}$.
\end{enumerate}
\end{lemma}
\begin{proof}
	Write $y=\tf_j^*u_b$, with $b\in B_{\beta-\alpha_j}$.
	For $i\ne j$,~\eqref{eq:raising-Y-different} gives
	\begin{equation}\label{eq:residue-different-colors}
		\te_i y\bmod qL_{\beta-\alpha_i}
		=\tf_j^*\te_i b\in B_{\beta-\alpha_i}\cup\{0\}.
	\end{equation}
	If this residue is nonzero, the lower inverse property and
	\eqref{eq:kashiwara-commute} give
	\[
	y-\tf_i\te_i y
	=\tf_j^*(u_b-\tf_i\te_i u_b)\in qY_\beta\subseteq qS_\beta.
	\]
	
	For $i=j$, Lemma~\ref{lem:lower-double} gives
	\begin{equation}\label{eq:u-local-error}
		u_b=z_{r,n}(h)+qv_0,\qquad
		v_0\in L_{\beta-\alpha_i},\qquad (h,h)\in1+q\A.
	\end{equation}
	Set $\delta=\beta-(r+n+1)\alpha_i$,
	$t=\langle h_i,\wt h\rangle$ and
	$z^+=\tf_i^*z_{r,n}(h)=z_{r,n+1}(h)$.
	Then $h\in H_{i,\delta}\cap L_\delta$ and
	$\height\delta=H-1-r-n<H$.
	By \eqref{eq:double-pairing}, \eqref{eq:lower-norm-test}
	and Lemma~\ref{lem:local-in-S},
	\[
	Z(h)_\mu\subseteq L_\mu
	\quad(\mu\in Q_+,\ \height\mu<H),\qquad
	Z(h)_\beta\subseteq S_\beta.
	\]
	Applying~\eqref{eq:local-e-rule} before and after right
	lowering, via Corollary~\ref{cor:local-in-U} and
	\eqref{eq:raising-Y}, gives
	\begin{equation}\label{eq:residue-same-color}
		\te_i y\bmod qL_{\beta-\alpha_i}
		=\begin{cases}
			\tf_i^*\te_i b,&r+n<t,\\
			b,&r+n\geq t.
		\end{cases}
	\end{equation}
	This proves~\textup{(i)} by the induction hypothesis.
	
	Suppose $\te_i y\notin qL_{\beta-\alpha_i}$.
By~\eqref{eq:u-local-error} and~\eqref{eq:raising-Y},
$\te_i y-\te_i z^+\in qL_{\beta-\alpha_i}$, so
$\te_i z^+\notin qZ(h)_{\beta-\alpha_i}$.
	The local rules~\eqref{eq:local-f-rule}--\eqref{eq:local-e-rule}
	give $z^+-\tf_i\te_i z^+\in qZ(h)_\beta$.

	Also,~\eqref{eq:XY-definitions} and~\eqref{eq:raising-Y} give
	$\tf_i^*v_0\in Y_\beta$ and
	$\tf_i\te_i\tf_i^*v_0\in X_\beta$. Hence
	\[
	\begin{aligned}
		y-\tf_i\te_i y
		=z^+-\tf_i\te_i z^+
		+q(\tf_i^*v_0-\tf_i\te_i\tf_i^*v_0)
		\in qZ(h)_\beta+q(Y_\beta+X_\beta)
		\subseteq qS_\beta,
	\end{aligned}
	\]
	proving~\textup{(ii)}.
	
	For~\textup{(iii)}, if $u_b=1$, then $y=f_j$ and $\te_jy=1$.
	Otherwise write $u_b=\tf_k w$ with $w$ a lower word.
	Lower-word nonvanishing, lower star invariance and
	\eqref{eq:string-identities} give
	\[
	\te_k b=w+qL_{\beta-\alpha_j-\alpha_k}\ne0,
	\qquad \te_j^*\tf_j^*\te_k b=\te_k b.
	\]
	Thus $\tf_j^*\te_k b\ne0$, and
	\eqref{eq:residue-different-colors} and
	\eqref{eq:residue-same-color} give
	$\te_k y\notin qL_{\beta-\alpha_k}$.
\end{proof}

\subsection{Equality of lattices and construction of the basis}

\begin{proposition}\label{prop:XY-equality}
At degree $\beta$,
\begin{equation}\label{eq:XY-equality}
 X_\beta=Y_\beta=S_\beta.
\end{equation}
\end{proposition}
\begin{proof}
	For $y\in\mathcal G_\beta^R$, choose $i$ as in
	Lemma~\ref{lem:recovery}\textup{(iii)}.
	By~\eqref{eq:raising-Y} and~\eqref{eq:recovery-error},
	\[
	y=\tf_i\te_i y+(y-\tf_i\te_i y)
	\in X_\beta+qS_\beta.
	\]
	Hence $S_\beta=X_\beta+Y_\beta=X_\beta+qS_\beta$.

	Finite generation and Lemma~\ref{lem:lattice-facts}\textup{(ii)}
	give $S_\beta=X_\beta$. Thus~\eqref{eq:XY-star} yields $Y_\beta=X_\beta^*=S_\beta^*=S_\beta=X_\beta$.
\end{proof}

By Proposition~\ref{prop:XY-equality},
Lemma~\ref{lem:raising-on-Y} and~\eqref{eq:XY-star} now give
\begin{equation}\label{eq:current-stability}
 \te_iL_\beta\subseteq L_{\beta-\alpha_i}\quad(i\in I),\qquad L_\beta^*=L_\beta.
\end{equation}

Put
\begin{equation}\label{eq:left-right-residue-sets}
 B_\beta^L=\{w+qL_\beta:w\in\mathcal W(1)\cap\Ui_{-\beta}\},
 \qquad B_\beta^R=\{y+qL_\beta:y\in\mathcal G_\beta^R\}.
\end{equation}
Every left-word residue is nonzero: if $\tf_i u\in qL_\beta$, Equations~\eqref{eq:current-stability} and~\eqref{eq:string-identities} give $u\in qL_{\beta-\alpha_i}$, contrary to the induction hypothesis. Every right-generator residue is nonzero by Lemma~\ref{lem:recovery}\textup{(iii)} and the same raising stability.

\begin{lemma}\label{lem:current-basis}
The sets in~\eqref{eq:left-right-residue-sets} coincide with $B_\beta$ and form a star-stable basis of $L_\beta/qL_\beta$. They satisfy the raising and inverse properties in~\eqref{eq:crystal-axioms} for arrows between degrees $\beta-\alpha_i$ and $\beta$.
\end{lemma}
\begin{proof}
Lemma~\ref{lem:recovery} and~\eqref{eq:XY-equality} give $B_\beta^R\subseteq B_\beta^L$. For $b=\tf_j u+qL_\beta\in B_\beta^L$, lower star invariance gives $b'=u^*+qL_{\beta-\alpha_j}\in B_{\beta-\alpha_j}$. Thus
\[
 (\tf_j u)^*=\tf_j^*u^*\equiv\tf_j^*u_{b'}\pmod{qL_\beta},
 \qquad *B_\beta^L\subseteq B_\beta^R\subseteq B_\beta^L.
\]
Applying the involution $*$ to the outer inclusion gives equality throughout:
$*B_\beta^L=B_\beta^R=B_\beta^L=B_\beta$.
Lemma~\ref{lem:recovery} gives single-term raising and $b=\tf_i\te_i b$ whenever $\te_i b\ne0$; the converse inverse identity is~\eqref{eq:string-identities}.

For independence, suppose $\sum_{b\in B_\beta}a_bb=0$, $a_b\in\mathbb Q$, and fix $b_0$. Choose $i$ with $\te_i b_0\ne0$ by Lemma~\ref{lem:recovery}\textup{(iii)}. If $\te_i b=\te_i b_0\ne0$, recovery gives $b=\tf_i\te_i b_0=b_0$. Applying $\te_i$ to the relation therefore isolates the coefficient $a_{b_0}$ in the independent lower basis, so $a_{b_0}=0$. Spanning follows from~\eqref{eq:word-lattices}.
\end{proof}

\subsection{Near-orthonormality}

\begin{lemma}\label{lem:current-orthogonal}
At degree $\beta$,
\begin{equation}\label{eq:current-orthogonal}
 (L_\beta,L_\beta)\subseteq\A,\qquad (b,b')_0=\delta_{bb'}\quad(b,b'\in B_\beta).
\end{equation}
\end{lemma}
\begin{proof}
All left string coefficients of a lattice vector of height at most $H$ belong to their respective lattices, since
$x_n=P_i\te_i^n x$ and $P_i=1-\tf_i\te_i$
by~\eqref{eq:negative-operators} and~\eqref{eq:string-identities}, and all these operations preserve the relevant lattices by~\eqref{eq:current-stability} and the induction hypothesis.
For $x\in L_{\beta-\alpha_i}$ and $y\in L_\beta$, write $x=\sum_a f_i^{(a)}x_a$ and $y=\sum_b f_i^{(b)}y_b$. Corollary~\ref{cor:form-strings} gives
\begin{equation}\label{eq:adjoint-modq-first}
\begin{aligned}
 (\tf_i x,y)=\sum_{a\geq0}\gamma_{i,a+1}(x_a,y_{a+1}),\quad
 (x,\te_i y)=\sum_{a\geq0}\gamma_{i,a}(x_a,y_{a+1}).
\end{aligned}
\end{equation}
Every paired vector lies in $L_{\beta-(a+1)\alpha_i}$, of height less than $H$; the current-height coefficient $y_0$ does not occur. Lower regularity and $\gamma_{i,a}\in1+q\A$ therefore make these expressions regular and congruent modulo $q\A$.

Equations~\eqref{eq:adjoint-modq-first} and~\eqref{eq:lattice-recursion} give $(L_\beta,L_\beta)\subseteq\A$. For $b=\tf_i c\in B_\beta$, the congruence gives $(b,b')_0=(c,\te_i b')_0=\delta_{bb'}$ by lower orthonormality and the inverse property of Lemma~\ref{lem:current-basis}.
\end{proof}

Since $\beta$ was arbitrary of height $H$,~\eqref{eq:current-stability} and Lemmas~\ref{lem:current-basis}--\ref{lem:current-orthogonal} complete the induction. Homogeneity of the form then gives~\eqref{eq:main-orthonormal} on $\Li$, proving Theorem~\ref{thm:main}\textup{(i)}.

\begin{corollary}\label{cor:global-norm}
	For every $\beta\in Q_+$ and $x\in\Ui_{-\beta}$,
	\begin{equation}\label{eq:global-norm-test}
		x\in L_\beta\Longleftrightarrow(x,x)\in\A,
		\qquad
		x\in qL_\beta\Longleftrightarrow\val((x,x))\geq2.
	\end{equation}
	Moreover,
	\begin{equation}\label{eq:global-self-duality}
		\Li=\{x\in\Ui:(x,\Li)\subseteq\A\}.
	\end{equation}
	For every color $i$, the coefficients and summands
	of~\eqref{eq:double-decomposition} for $x\in L_\beta$
	belong to their respective lattices.
	For a lowering-word lift of $b\in\Bi$, exactly one
	double-string position survives modulo $q\Li$.
\end{corollary}
\begin{proof}
	Apply Lemma~\ref{lem:lattice-facts}\textup{(iii)}
	to a word-lift basis and~\eqref{eq:current-orthogonal}
	in each degree to obtain~\eqref{eq:global-norm-test}.
	
	For~\eqref{eq:global-self-duality}, fix $\beta\in Q_+$.
	If $\Ui_{-\beta}=0$, there is nothing to prove.
	Otherwise choose a word-lift basis $u_1,\ldots,u_d$ of
	$L_\beta$ and put $G=((u_a,u_b))_{a,b}$. Then $G\in I_d+q\operatorname{Mat}_d(\A)
	\subseteq\operatorname{GL}_d(\A)$.

	For $x=\sum_a x_a u_a\in\Ui_{-\beta}$, symmetry gives
	\[
	(x,L_\beta)\subseteq\A
	\Longleftrightarrow G(x_a)_a\in\A^d
	\Longleftrightarrow (x_a)_a\in\A^d
	\Longleftrightarrow x\in L_\beta.
	\]
	Homogeneity of the form and the direct-sum grading of $\Ui$
	give~\eqref{eq:global-self-duality}.

	The final assertions follow from the proof of
	Lemma~\ref{lem:lower-double}, with~\eqref{eq:global-norm-test}
	replacing~\eqref{eq:lower-norm-test}; no height restriction is
	then needed.
\end{proof}

\section{Highest-weight modules by right-string truncation}\label{sec:highest}

Fix $\lambda\in P_+$ and put $M_\lambda=\pi_\lambda\Li$, with $\pi_\lambda$ as in~\eqref{eq:projection-map}. Lemmas~\ref{lem:full-word-lattice} and~\ref{lem:lattice-facts}\textup{(i)}, together with~\eqref{eq:highest-module}, make $M_\lambda$ a full graded lattice with finite free weight parts. We use Theorem~\ref{thm:main}\textup{(i)} and Corollary~\ref{cor:global-norm}, established in Section~\ref{sec:induction}.

\subsection{An exact rank-one quotient}
Fix $i$, put $v=q_i$ and $m=\langle h_i,\lambda\rangle$, and let $\operatorname{pr}_i:\Ui\to W_i(m)=\Ui/\Ui f_i^{m+1}$ be the quotient map. The right-string decomposition~\eqref{eq:primitive-generated} gives
\begin{equation}\label{eq:truncation-decomposition}
 \Ui f_i^{m+1}=\bigoplus_{n>m}N_i f_i^{(n)},\qquad
 W_i(m)=\bigoplus_{n=0}^{m}\operatorname{pr}_i(N_i f_i^{(n)}).
\end{equation}
For homogeneous $P$ of $i$-weight $s=s_i(P)$, define
\begin{equation}\label{eq:highest-E-pullback}
 \mathcal F_i^{[m]}P=f_iP,\qquad
 \mathcal E_i^{[m]}P
 =\frac{v^mD_iP-v^{-m-s-2}\partial_iP}{v-v^{-1}},\qquad
 \mathcal K_i^{[m]}P=v^{m+s}P.
\end{equation}
The basis~\eqref{eq:standard-rank-one} and decomposition~\eqref{eq:truncation-decomposition} define a $\kk$-linear isomorphism
\begin{equation}\label{eq:truncation-isomorphism}
 \Theta_{i,m}:N_i^{\rm ad}\otimes V_v(m)\xrightarrow{\sim}W_i(m),\qquad
 x\otimes v_{m,n}\longmapsto\operatorname{pr}_i(xf_i^{(n)}).
\end{equation}
Since $f_i^{m+1}u_\lambda=0$, there is also a surjection $\rho_{i,\lambda}:W_i(m)\to V(\lambda)$, $\operatorname{pr}_i(P)\mapsto Pu_\lambda$, satisfying $\pi_\lambda=\rho_{i,\lambda}\operatorname{pr}_i$.

\begin{proposition}\label{prop:truncation-module}
The operators in~\eqref{eq:highest-E-pullback}, including $(\mathcal K_i^{[m]})^{-1}$, preserve $\Ui f_i^{m+1}$ and make $W_i(m)$ an integrable rank-one module. The map $\Theta_{i,m}$ is a module isomorphism, and $\rho_{i,\lambda}$ is a module homomorphism.
\end{proposition}
\begin{proof}
For $x\in N_i$ of $i$-weight $s$ and $n\geq0$, the derivation rules give
\[
 D_i(xf_i^{(n)})=v^{1-n}xf_i^{(n-1)},\qquad
 \partial_i(xf_i^{(n)})=(\partial_i x)f_i^{(n)}
       +v^{s+1-n}xf_i^{(n-1)}.
\]
Substitute these formulas and $s_i(xf_i^{(n)})=s-2n$ into~\eqref{eq:highest-E-pullback}. Using~\eqref{eq:adjoint-definition} gives
\begin{align}
 f_i(xf_i^{(n)})
 &=(\adF_i x)f_i^{(n)}+v^s[n+1]_vxf_i^{(n+1)},
 \label{eq:truncation-F}\\
 \mathcal E_i^{[m]}(xf_i^{(n)})
 &=v^{-m+2n}(\adE_i x)f_i^{(n)}
   +[m-n+1]_vxf_i^{(n-1)}.
 \label{eq:truncation-E}
\end{align}
The second coefficient is $(v^{m+1-n}-v^{-m-1+n})/(v-v^{-1})$. It vanishes at $n=m+1$; for $n>m+1$ the lowered right coordinate still exceeds $m$. 
Thus the left ideal in~\eqref{eq:truncation-decomposition}
is preserved by~\eqref{eq:truncation-F}--\eqref{eq:truncation-E}
and by the weight operators $\mathcal K_i^{[m]}$
and $(\mathcal K_i^{[m]})^{-1}$.
Their quotient actions agree with~\eqref{eq:coproduct-rank-one} under~\eqref{eq:truncation-isomorphism}, including the $K$-weight $m+s-2n$. Lemma~\ref{lem:adjoint-module} and Corollary~\ref{cor:rank-one-semisimple} prove the integrability and isomorphism assertions.

For homogeneous $P$ of $i$-weight $s$, the identities
$D_i(f_jP)=\delta_{ij}v^sP+f_jD_iP$ and
$\partial_i(f_jP)=\delta_{ij}P+v^{-a_{ij}}f_j\partial_iP$, together with $s_i(f_jP)=s-a_{ij}$, give
\begin{equation}\label{eq:highest-intertwining-recursion}
 \mathcal E_i^{[m]}(f_jP)-f_j\mathcal E_i^{[m]}P
 =\delta_{ij}[m+s]_vP,\qquad \mathcal E_i^{[m]}1=0.
\end{equation}
Equation~\eqref{eq:module-relations} gives~\eqref{eq:highest-intertwining-recursion} on $V(\lambda)$. Induction on word length therefore yields
$\pi_\lambda\mathcal E_i^{[m]}P=e_i\pi_\lambda P$ and $\pi_\lambda\mathcal K_i^{[m]}P=K_i\pi_\lambda P$.
Together with $\pi_\lambda\mathcal F_i^{[m]}=f_i\pi_\lambda$, this proves that $\rho_{i,\lambda}$ is a module homomorphism.
\end{proof}

Since $\rho_{i,\lambda}$ is surjective, $V(\lambda)$ is a quotient of a direct sum of standard rank-one modules. Corollary~\ref{cor:rank-one-semisimple} supplies its string decomposition. Write $\te_i^W,\tf_i^W$ for the module Kashiwara operators on $W_i(m)$. The homomorphism assertion of Proposition~\ref{prop:truncation-module} and Corollary~\ref{cor:rank-one-semisimple} give
\begin{equation}\label{eq:truncation-shifts}
 \rho_{i,\lambda}\te_i^W=\te_i^\lambda\rho_{i,\lambda},\qquad
 \rho_{i,\lambda}\tf_i^W=\tf_i^\lambda\rho_{i,\lambda}.
\end{equation}

\subsection{The quotient lattice and operator comparison}
Put $\mathcal H_{i,\gamma}=H_{i,\gamma}\cap L_\gamma$ for $\gamma\in Q_+$ and $\mathcal H_{i,\gamma}=0$ otherwise. Each nonzero $\mathcal H_{i,\gamma}$ is a full finite free lattice in $H_{i,\gamma}$: $\A$ is a discrete valuation ring, and a sufficiently large power of $q$ takes any vector of $H_{i,\gamma}$ into $L_\gamma$.

\begin{lemma}\label{lem:double-lattice-direct}
For every $\beta\in Q_+$,
\begin{equation}\label{eq:double-lattice-direct}
 L_\beta=\bigoplus_{r,n}
 \adF_i^{(r)}\mathcal H_{i,\beta-(r+n)\alpha_i}f_i^{(n)},
\end{equation}
with the ranges in~\eqref{eq:double-decomposition}.
\end{lemma}
\begin{proof}
Corollary~\ref{cor:global-norm} puts the highest coefficients of every lattice vector in the indicated $\mathcal H_{i,\gamma}$. Conversely,~\eqref{eq:double-pairing} and~\eqref{eq:global-norm-test} put every indicated summand in $L_\beta$. Directness follows from Proposition~\ref{prop:double}.
\end{proof}

By~\eqref{eq:truncation-decomposition}, the image of~\eqref{eq:double-lattice-direct} under $\operatorname{pr}_i$ is the same direct sum restricted to $0\leq n\leq m$. Put $L_i^W=\operatorname{pr}_i\Li$.
\begin{lemma}\label{lem:quotient-comparison}
The lattice $L_i^W$ is stable under $\te_i^W,\tf_i^W$, and
\begin{equation}\label{eq:quotient-f-comparison}
 \tf_i^W\operatorname{pr}_i x-
 \operatorname{pr}_i\tf_i x\in qL_i^W\qquad(x\in\Li).
\end{equation}
If $x$ is a lowering-word lift of $b\in\Bi$ and $\operatorname{pr}_i x\notin qL_i^W$, then
\begin{equation}\label{eq:quotient-e-comparison}
 \te_i^W\operatorname{pr}_i x-
 \operatorname{pr}_i\te_i x\in qL_i^W.
\end{equation}
\end{lemma}
\begin{proof}
	Choose an $\A$-basis of each $\mathcal H_{i,\gamma}$.
	Lemma~\ref{lem:double-lattice-direct},
	Corollary~\ref{cor:local-in-U} and $\Theta_{i,m}$ identify
	$\Li$ and $L_i^W$ with direct sums of corresponding infinite
	and finite local lattices. Their stability follows from
	Proposition~\ref{prop:local-rule}.
	
	For $\gamma\in Q_+$, $h\in\mathcal H_{i,\gamma}$ and
	$0\leq r\leq t_\gamma$, the local
	rules~\eqref{eq:local-f-rule}--\eqref{eq:local-e-rule}
	give, modulo $qL_i^W$,
	\[
	\begin{aligned}
		\tf_i^W\operatorname{pr}_i z_{r,n}(h)
		&\equiv\operatorname{pr}_i\tf_i z_{r,n}(h)
		&&(n\geq0),\\
		\te_i^W\operatorname{pr}_i z_{r,n}(h)
		&\equiv\operatorname{pr}_i\te_i z_{r,n}(h)
		&&(0\leq n\leq m).
	\end{aligned}
	\]
	For $n>m$, both possible lowering targets are killed by
	$\operatorname{pr}_i$.
	The first congruence proves~\eqref{eq:quotient-f-comparison}
	by $\A$-linearity.
	
	For a lowering-word lift $x$ as in the statement,
	Corollary~\ref{cor:global-norm} gives $x=z+qw$, where
	$z=z_{r,n}(h)$, $h\in\mathcal H_{i,\gamma}$ and $w\in\Li$.
	Since $\operatorname{pr}_i z=0$ for $n>m$, the hypothesis
	$\operatorname{pr}_i x\notin qL_i^W$ forces $n\leq m$.
	The second congruence and stability give
	\[
	\te_i^W\operatorname{pr}_i x
	\equiv\te_i^W\operatorname{pr}_i z
	\equiv\operatorname{pr}_i\te_i z
	\equiv\operatorname{pr}_i\te_i x
	\pmod{qL_i^W},
	\]
	which is~\eqref{eq:quotient-e-comparison}.
\end{proof}

\begin{proposition}\label{prop:image-lattice}
The image lattice $M_\lambda$ equals $\Ll$ and is stable under every $\te_i^\lambda,\tf_i^\lambda$. Moreover,
\begin{equation}\label{eq:highest-f-comparison}
 \tf_i^\lambda\pi_\lambda x-\pi_\lambda\tf_i x\in qM_\lambda
 \qquad(x\in\Li),
\end{equation}
and, for every lift $x\in\Li$ of $b\in\Bi$ with $\pi_\lambda x\notin qM_\lambda$,
\begin{equation}\label{eq:highest-e-comparison}
 \te_i^\lambda\pi_\lambda x-\pi_\lambda\te_i x\in qM_\lambda.
\end{equation}
\end{proposition}
\begin{proof}
Since $M_\lambda=\rho_{i,\lambda}L_i^W$, equation~\eqref{eq:truncation-shifts} and Lemma~\ref{lem:quotient-comparison} prove stability and~\eqref{eq:highest-f-comparison}. If $\pi_\lambda x\notin qM_\lambda$, then $\operatorname{pr}_i x\notin qL_i^W$. A lowering-word lift of the same $b$ differs from $x$ by $q\Li$, so its quotient residue also survives. Apply~\eqref{eq:quotient-e-comparison} to this lift and then $\rho_{i,\lambda}$; stability of both lattices gives~\eqref{eq:highest-e-comparison} for $x$.

Stability and $u_\lambda\in M_\lambda$ give $\Ll\subseteq M_\lambda$. Iterating~\eqref{eq:highest-f-comparison} yields
\begin{equation}\label{eq:highest-word-comparison}
 \pi_\lambda(\tf_{i_1}\cdots\tf_{i_r}1)
 \equiv\tf_{i_1}^\lambda\cdots\tf_{i_r}^\lambda u_\lambda
 \pmod{qM_\lambda}.
\end{equation}
Thus $M_\lambda=\Ll+qM_\lambda$. Each weight part of $\Ll$ is finitely generated by~\eqref{eq:word-lattices}, so Lemma~\ref{lem:lattice-facts}\textup{(ii)} gives $M_\lambda=\Ll$ weightwise.
\end{proof}

\begin{remark}\label{rem:nonzero-qualification}
The condition in~\eqref{eq:highest-e-comparison} is essential: in rank one, $f_i^{(m+1)}\in\Ker\pi_\lambda$ but $\te_i f_i^{(m+1)}=f_i^{(m)}\notin\Ker\pi_\lambda$ by~\eqref{eq:standard-rank-one}. Thus the negative-half raising operator does not descend through $\Ker\pi_\lambda$.
\end{remark}

\subsection{The highest-weight crystal basis}
\begin{proof}[Proof of Theorem~\ref{thm:main}\textup{(ii)--(iii)}]
	Proposition~\ref{prop:image-lattice} gives a full stable lattice
	$\Ll$, and~\eqref{eq:highest-word-comparison} gives the
	homogeneous spanning set
	\[
	\Bl=(\overline\pi_\lambda\Bi)\setminus\{0\}
	\subseteq\Ll/q\Ll.
	\]
	For $b\in\Bi$ and $c=\overline\pi_\lambda b\ne0$,
	\eqref{eq:highest-f-comparison}--\eqref{eq:highest-e-comparison}
	and the negative-half crystal properties give
	$\te_i^\lambda c,\tf_i^\lambda c\in\Bl\cup\{0\}$ and
	\begin{align}
		\tf_i^\lambda\te_i^\lambda c
		&=\overline\pi_\lambda\tf_i\te_i b=c
		\quad \text{if }\te_i^\lambda c\ne0,
		\label{eq:highest-inverse-one}\\
		\te_i^\lambda\tf_i^\lambda c
		&=\overline\pi_\lambda\te_i\tf_i b=c
		\quad \text{if }\tf_i^\lambda c\ne0.
		\label{eq:highest-inverse-two}
	\end{align}
	In~\eqref{eq:highest-inverse-two}, the raising comparison
	is applied to $\tf_i b$, whose image is $\tf_i^\lambda c\ne0$.
	
	Every non-top $c\in\Bl$ has a last lowering step
	$c=\tf_i^\lambda d$ with $d\in\Bl$, since $c\ne0$.
	Thus~\eqref{eq:highest-inverse-two} gives
	$\te_i^\lambda c=d\ne0$.
	We prove independence by induction on $\height(\lambda-\mu)$.
	The top case follows from $(\Ll)_\lambda=\A u_\lambda$.
	For $\mu\ne\lambda$, consider
	\[
	\sum_{\substack{c\in\Bl\\\wt c=\mu}}a_cc=0,
	\qquad a_c\in\mathbb Q.
	\]
	For each $c_0$ in this relation, choose $i$ with
	$\te_i^\lambda c_0\ne0$.
	By~\eqref{eq:highest-inverse-one},
	\[
	\te_i^\lambda c=\te_i^\lambda c_0\ne0
	\quad\Longrightarrow\quad
	c=\tf_i^\lambda\te_i^\lambda c_0=c_0.
	\]
	Applying $\te_i^\lambda$ to the relation and using independence
	at weight $\mu+\alpha_i$ gives $a_{c_0}=0$.
	This proves~\textup{(ii)}.
	
	The image description gives surjectivity
	in~\eqref{eq:main-projection}.
	For $b,b'\in\Bi$ with
	$\overline\pi_\lambda b=\overline\pi_\lambda b'=c\ne0$,
	we prove $b=b'$ by induction on $\height(\lambda-\wt c)$.
	The top case has $b=b'=1+q\Li$.
	Otherwise choose $i$ with $\te_i^\lambda c\ne0$.
	By~\eqref{eq:highest-e-comparison},
	\[
	\overline\pi_\lambda\te_i b
	=\te_i^\lambda c
	=\overline\pi_\lambda\te_i b'\ne0.
	\]
	Induction gives $\te_i b=\te_i b'$, and hence $b=\tf_i\te_i b=\tf_i\te_i b'=b'$.
	Finally,~\eqref{eq:highest-f-comparison}--\eqref{eq:highest-e-comparison}
	induce~\eqref{eq:main-operator-projection}, proving~\textup{(iii)}.
\end{proof}


\begin{thebibliography}{9}
	
	\bibitem{BaumannKamnitzerKnutson2021}
	P.~Baumann, J.~Kamnitzer, and A.~Knutson,
	\emph{The Mirkovi\'c--Vilonen basis and Duistermaat--Heckman measures},
	Acta Math. \textbf{227} (2021), no.~1, 1--101.
	
	\bibitem{BerensteinKazhdan2007}
	A.~Berenstein and D.~Kazhdan,
	\emph{Geometric and unipotent crystals II:
		From unipotent bicrystals to crystal bases},
	in \emph{Quantum Groups},
	Contemp. Math. \textbf{433},
	Amer. Math. Soc., Providence, RI, 2007, 13--88.
	
	\bibitem{Kashiwara1991}
	M.~Kashiwara,
	\emph{On crystal bases of the $Q$-analogue of universal enveloping algebras},
	Duke Math. J. \textbf{63} (1991), no.~2, 465--516.
	
	\bibitem{Kashiwara1995}
	M.~Kashiwara,
	\emph{On crystal bases},
	in \emph{Representations of Groups} (Banff, AB, 1994),
	CMS Conf. Proc. \textbf{16},
	American Mathematical Society, Providence, RI, 1995, 155--197.
	
	\bibitem{Lusztig1993}
	G.~Lusztig,
	\emph{Introduction to Quantum Groups},
	Progress in Mathematics, vol.~110,
	Birkh\"auser Boston, Boston, MA, 1993.
	
	\bibitem{Tingley2016}
	P.~Tingley,
	\emph{Elementary construction of Lusztig's canonical basis},
	in \emph{Groups, Rings, Group Rings, and Hopf Algebras},
	Contemp. Math. \textbf{688},
	Amer. Math. Soc., Providence, RI, 2017, 265--277.
	
\end{thebibliography}
\end{document}